\documentclass[11pt]{article}

\usepackage[utf8]{inputenc}
\usepackage[T1]{fontenc}
\usepackage{lmodern}
\usepackage[margin=1in]{geometry}
\usepackage{microtype}

\usepackage{amsmath,amssymb,amsthm,mathtools}
\usepackage{aliascnt}
\usepackage{booktabs}
\usepackage{float}
\usepackage{xcolor}
\usepackage{tikz}
\usetikzlibrary{arrows.meta}
\usepackage{enumitem}

\usepackage[authoryear,round]{natbib}
\usepackage[colorlinks=true,
            linkcolor=blue!50!black,
            citecolor=blue!50!black,
            urlcolor=blue!50!black]{hyperref}
\usepackage[capitalise,noabbrev]{cleveref}
\providecommand{\doi}[1]{\href{https://doi.org/#1}{doi: {\urlstyle{rm}\nolinkurl{#1}}}}

\theoremstyle{plain}
\newtheorem{theorem}{Theorem}

\newcommand{\newsharedtheorem}[2]{%
  \newaliascnt{#1}{theorem}%
  \newtheorem{#1}[#1]{#2}%
  \aliascntresetthe{#1}}
\newsharedtheorem{proposition}{Proposition}
\newsharedtheorem{lemma}{Lemma}
\newsharedtheorem{corollary}{Corollary}

\theoremstyle{definition}
\newsharedtheorem{definition}{Definition}
\newsharedtheorem{example}{Example}
\newsharedtheorem{question}{Open question}

\theoremstyle{remark}
\newsharedtheorem{remark}{Remark}
\newtheorem*{notegraph}{Remark}

\crefname{question}{Open question}{Open questions}

\newcommand{\N}{\mathbb{N}}
\newcommand{\Prob}{\mathbb{P}}
\newcommand{\ind}{\mathbf{1}}
\newcommand{\Unif}{\mathrm{Unif}}
\newcommand{\iid}{\overset{\text{iid}}{\sim}}
\newcommand{\eqd}{\overset{d}{=}}
\newcommand{\data}{\mathcal{D}}
\newcommand{\DAGs}[1]{\mathcal{G}_{#1}}    
\newcommand{\dedge}{\rightarrow}                
\newcommand{\bedge}{\leftrightarrow}          
\newcommand{\anc}[1]{\prec_{#1}}       
\newcommand{\pa}{\mathrm{pa}}
\newcommand{\proj}[1]{\mathcal{P}_{#1}}   
\newcommand{\projdir}[1]{\mathcal{P}^{\dedge}_{#1}}
\newcommand{\induced}[2]{#1[#2]}             
\newcommand{\lin}{\operatorname{ext}}     
\newcommand{\PU}{\mathsf{U}}                    
\newcommand{\PO}{\mathsf{O}}                 
\newcommand{\Wp}{W_{p}}                 
\newcommand{\Rdir}{R_{\mathrm{dir}}}
\newcommand{\Rbi}{R_{\mathrm{bi}}}
\newcommand{\doop}{\mathrm{do}}

\title{Prior Beliefs about Causal Structure: On the Consequences of Assuming Exchangeability}

\author{Mauricio Gonzalez-Soto\\
        \small Tecnologico de Monterrey, Monterrey, M\'exico}

\date{16 December 2026}
\begin{document}
\maketitle

\begin{abstract}
In Bayesian nonparametric inference, an agent may choose a prior over causal graphs on the grounds of symmetry and full support without having considered what probabilities she wishes to assign to particular causal claims. To what extent are these probabilities already determined by such requirements? In this work we consider an agent who is able to decide which variables to measure from a countably infinite collection of potential variables. The agent represents her uncertainty about the causal structure of her environment by means of an exchangeable probability distribution over directed acyclic graphs (DAGs). We show that the exchangeability assumption imposes restrictions on the causal structures to which the agent can assign positive probability, even when her prior has full support under restriction. In particular, with probability one, enlarging any finite set of measured variables by a finite number of additional variables leaves unchanged the directed and bidirected edges of the latent projection among the originally measured variables. For instance, upon learning that the restriction to three variables consists precisely of the chain $X\dedge T\dedge Y$, the agent assigns probability one to the existence of another directed path from $X$ to $Y$ which avoids $T$. We also show that if all finite latent projections are almost surely free of bidirected edges, the original DAG is almost surely empty. For finite systems under a random order prior, we obtain bounds on the probability that measuring additional variables removes edges from the projection. Finally, we give conditions under which, for any strictly positive joint distribution of the measured variables, the same finite DAG and the same observational distribution are compatible with positive, negative and zero causal risk differences for a binary treatment and outcome.
\end{abstract}


\section{Introduction}\label{sec:intro}
Bayesian nonparametric inference is Bayesian inference on an
infinite-dimensional parameter space, such as the set of all probability distributions on the real line or the set of all graphs on a countably infinite set of vertices \citep{hjort2010bayesian,muller2015bayesian,ghosal2017fundamentals}. In the parametric case, the standard practice is to assign a prior to a finite-dimensional parameter $\theta$ of a family $p(x\mid\theta)$. In nonparametric distribution estimation we may assign a prior directly to the unknown distribution $P$ of the observations.

Consider the Dirichlet process defined by \citet{ferguson1973bayesian}, whose parameters are a base probability measure $G_0$ on a Polish space and a concentration parameter $\alpha>0$. We draw $P$ from this process and then $X_1,X_2,\ldots\mid P\iid P$. The Dirichlet Process is such that for each finite measurable partition $A_1,\ldots,A_k$ we have
\[
  (P(A_1),\ldots,P(A_k))\sim
  \mathrm{Dirichlet}\bigl(\alpha G_0(A_1),\ldots,\alpha G_0(A_k)\bigr),
\]
with $P(A_i)=0$ almost surely if $G_0(A_i)=0$.

A well-known property of the Dirichlet process is that $P$ is
discrete with probability one. If $G_0$ has full support, as is
the case for a normal distribution with positive variance on the
real line, every weak neighborhood of every probability measure
on the sample space has positive prior probability \citep{blackwell1973discreteness,ferguson1973bayesian,ghosal2017fundamentals}.

A similar situation arises when we wish to assign a probability
distribution over graphs. Several constructions are available for
this purpose, among them exchangeable random graphs generated by
graphons \citep{orbanz2015bayesian}, the infinite relational model
\citep{kemp2006learning}, sparse graphs obtained from random
measures \citep{caron2017sparse} and exchangeable directed graphs
\citep{cai2016priors}. Given the difficulty of specifying a prior
which represents our beliefs about all the possible graphs, we may
choose a default prior on account of its support and tractability \citep{ghosal2017fundamentals}. As in the example of the Dirichlet process, in doing so we may have assigned probability one to an event which we had never considered. If we use such a prior over causal graphs on infinitely many potential variables, what does it impose, with probability one, on the graph over the variables we actually measure? 

Suppose, for instance, that we wish to know the prior
beliefs of an agent about the causal structure of her
environment. We could ask her several questions. What
probability does she assign to $X$ being a cause of $Y$?
What is the probability that $X$ and $Y$ have a common
cause? If $X$ is an ancestor of $Y$, what probability
does she assign to every directed path from $X$ to $Y$
passing through a third variable $T$?

On the other hand, the agent may have chosen a prior
over graphs simply because it satisfies certain properties
which she considers desirable. It is then of interest
to ask to what extent she has already answered the
previous questions by choosing such a prior.

The problem of learning the causal structure of an
environment by an agent who is able to perform actions
and observe their consequences was considered in \citet{gonzalezsoto2023learning}. In that work, the agent
was able to update her beliefs about the existence of
causal relations between pairs of variables. Also, in
\citet{gonzalezsoto2025erkenntnis} it was shown how an
agent can make use of her beliefs about possible causal
models in order to assign probabilities to the
consequences of her available actions.

In the first of these works it was assumed that the set of variables
was given to the agent and that there were no unobserved common
causes of these variables. Suppose now that the agent herself has
to decide \textit{which variables to measure}. If, in the graph corresponding to the variables she has measured, there is an arrow from $X$ to $Y$, can this arrow disappear when she measures a third variable $T$?

Consider, for example, the relation between smoking and lung cancer.
Let $X$, $T$ and $Y$ denote smoking, tar deposits in the lungs
and lung cancer, respectively. Suppose, for the sake of the
example, that the only directed path from $X$ to $Y$ in the
causal graph is $X\dedge T\dedge Y$. An agent who measures smoking
and lung cancer will represent the existence of such a path by
an arrow from $X$ to $Y$ in the latent projection. If she also
measures tar deposits, she will have the two arrows $X\dedge T$
and $T\dedge Y$, and the arrow from $X$ to $Y$ will disappear.
The agent has made no intervention on any of the three variables.

We are interested in the probability that the agent assigns to
this last possibility when specifying a prior over causal structures.
One way of specifying such a prior is to consider all the variables
which the agent could eventually measure, assign a probability
distribution over directed acyclic graphs (DAGs) having these
variables as vertices and, once she has chosen a finite set of
variables, obtain the corresponding graph. We will assume that
the collection of potential variables is countably infinite.
If the agent has no information which would lead her to distinguish
one variable from another when assigning the prior, she might
require that any finite permutation of the variables leave such
a distribution unchanged. This is the assumption of exchangeability
that we will use throughout this work.

Suppose that the agent assigns positive probability to each DAG
over any finite set of variables when considering only the edges
of the original graph having both endpoints in this set. In
particular, she assigns positive probability to the graph
$X\dedge T\dedge Y$, with no edge from $X$ to $Y$, when restricting
the graph to these three variables. If we now tell the agent
that the restriction to these variables is precisely this chain,
what probability does she assign to the event that every directed
path from $X$ to $Y$ goes through $T$?

We will show that, under the assumptions just mentioned, this
probability is zero. Therefore, given the information about the
three variables, the agent is certain that there exists another
path going from $X$ to $Y$ through at least one of the variables
which she has yet to measure, avoiding $T$ altogether. The
information given to the agent concerns the edges of the graph.
Whether she could obtain this information by observing $X,T,Y$
is a separate problem.

The main point of this work is that exchangeability over a countably
infinite collection of potential variables imposes substantive
restrictions on the causal claims to which an agent can assign
positive probability, even when her prior has full support over the DAGs on each finite set of variables under restriction. In our example the agent may wish to give positive probability to the chain and, given the chain, to the event that every directed path from smoking to lung cancer
goes through tar deposits. She cannot do both by means of such a prior.

How might an agent come to treat smoking and lung cancer alike
when assigning her prior? Suppose she is given a set of $n$ variables and, before using any information about them, chooses an ordering uniformly at random. For each pair she includes the arrow allowed by the
order with probability $1/2$, independently of the other pairs.
This gives the prior on DAGs induced by order-MCMC with a uniform prior on
orders, equal weights for all compatible parent sets and no bound
on their size \citep{friedman2003being,ellis2008learning}.

Suppose now that she uses this rule for every $n$ to specify the
laws of the \emph{restrictions} of a single DAG. These laws are
invariant under relabeling and consistent under restriction.
Together these two requirements characterize the finite restriction
laws of an exchangeable random DAG on $\N$
(\cref{sec:prelim-exchangeability}). In the order example these laws
determine a unique prior under which every pair of measured
variables is joined by both a directed and a bidirected edge in
every finite latent projection, with probability one. An agent using this rule for a single fixed $n$ need not have assumed that there is an infinite DAG at all.

In \cref{sec:prelim} we describe the problem and in \cref{sec:dense}
we present our main result. In \cref{sec:kernels} we obtain the law
of the latent projection and compare two priors having full support
under restriction. We study the case of finitely many unmeasured
variables in \cref{sec:systems}. In \cref{sec:finite} we consider
the identification of causal effects and the updating of the
agent's beliefs. Finally, in \cref{sec:coherence} we study the
conditions under which the priors assigned to different sets of
variables are coherent, and in \cref{sec:discussion} we present
our conclusions.

\section{Prior probabilities over causal structures}\label{sec:prelim}
We will use a random DAG $G$ whose distribution will be denoted by
$\Pi$. We identify each potential variable with a natural number.
Whenever there is no possibility of confusion we will use the same
letter for a variable and for the vertex representing it in the graph.
All paths considered in this work are finite.

\subsection{Restriction and latent projection}\label{sec:prelim-projection}
For a set $V$ we write $\DAGs{V}$ for the set of DAGs on $V$, and
$[n]=\{1,\dots,n\}$. For a DAG $G$, $\pa_G(v)$ is the set of parents of $v$, and $i\anc{G}j$ means that $G$ contains a directed path of positive length from $i$ to $j$. We then say that $i$ is an \emph{ancestor} of $j$. Since $G$ is acyclic, $\anc{G}$ is a strict partial order, and two vertices are \emph{comparable} if one of them is an ancestor of the other. $G$ is \emph{transitively closed} if $i\anc{G}j$ implies $i\dedge j\in G$. For a set $V$ of vertices, the \emph{restriction} $\induced{G}{V}$ is the subgraph of $G$ induced by $V$. For $g\in\DAGs{V}$, $|g|$ is its number of edges and $\lin(g)$ its number of linear extensions, that is, of total orders of $V$ along which every edge of $g$ points
forward.

We say that $\Pi$ has \emph{full support under restriction} if
\[
 \Pi\{\induced{G}{V}=g\}>0
 \quad\text{for each finite }V\subset\N\text{ and each }g\in\DAGs{V}.
\]
An agent interested in the causal relations among the variables
in $V$ may also wish to take into account a path whose intermediate
vertices correspond to variables outside $V$. For this purpose we
will use the latent projection \citep{bongers2021foundations,richardson2023nested}.

\begin{definition}[Latent projection]\label{def:projection}
Let $G$ be a DAG on a countable set $\bar V$ and let $V\subset\bar V$ be finite. A directed path of positive length in $G$ is \emph{latent} if its intermediate vertices lie in $\bar V\setminus V$. The \emph{latent projection} $\proj{V}(G)$ is the mixed graph on $V$ in which, for distinct $i,j$, we include $i\dedge j$ if $G$ has a latent path from $i$ to $j$, and $i\bedge j$ if some $k\in\bar V\setminus V$ has latent paths to $i$ and to $j$. We write $\projdir{V}(G)$ for its directed part, and say that $\proj{V}(G)$ is \emph{saturated} if every pair of distinct vertices of $V$ is joined both by a directed and by a bidirected edge.
\end{definition}

We will use the following facts. First, latent projection preserves ancestry. A directed path of $G$ between vertices of $V$ splits, at the vertices of $V$ which it visits, into latent paths, so that $i$ is an ancestor of $j$ in $\projdir{V}(G)$ if and only if $i\anc{G}j$. In particular, $\projdir{V}(G)$ is acyclic. Second, projection may add arrows to the restriction. In fact, $\induced{G}{V}$ is a subgraph of $\projdir{V}(G)$, and the inclusion may be strict. If $G$ is the
chain $X\dedge Z\dedge Y$, then $\proj{\{X,Y\}}(G)$ contains $X\dedge Y$, while $\induced{G}{\{X,Y\}}$ is empty. A bidirected edge records a common
ancestor with the paths required by \cref{def:projection}. Its presence
alone implies neither statistical dependence nor confounding bias.
Finally, when $\bar V$ is finite, m-separation in $\proj{V}(G)$ coincides with d-separation in $G$ \citep{evans2016graphs,richardson2023nested}, so that, if every pair of vertices of $V$ is adjacent in $\proj{V}(G)$, the projection entails no conditional independence among the measured variables. When $\bar V$ is infinite, latent projection is a purely graphical operation. \cref{sec:prelim-infinite} explains how it relates to finite causal systems.

\subsection{Exchangeability and the agent's prior beliefs}\label{sec:prelim-exchangeability}

A random directed graph on $\N$ is an array $A=(A_{ij})_{i\neq j}$ of
$\{0,1\}$-valued random variables, where $A_{ij}=1$ means that the graph
contains $i\dedge j$. It is \emph{exchangeable} if
$(A_{\sigma(i)\sigma(j)})\eqd(A_{ij})$ for every finite permutation $\sigma$ of $\N$, that is, if its law does not depend on the labels of the vertices.

For example, we could permute the variables corresponding to
smoking and to tar deposits. The probability assigned to any
given graph must be the same as the probability assigned to the
relabeled graph on the corresponding finite set. Exchangeability
here refers to the labels of all potential variables, including
those the agent has yet to measure. The individuals on
whom the measurements are made play no role in this assumption.

For every random DAG $G$ on $\N$, the laws of the restrictions $\induced{G}{[n]}$, $n\ge1$, are consistent with one another, and exchangeability adds that the law of $\induced{G}{V}$, once its vertices are relabeled by $[|V|]$, depends only on $|V|$. Conversely, if a family $(\Pi_n)_{n\ge1}$ of laws on $\DAGs{[n]}$ is consistent under restriction and each $\Pi_n$ is invariant under relabeling of $[n]$, then, by Kolmogorov's extension theorem, it is the family of restrictions
of a random DAG on $\N$, which is exchangeable because every finite permutation of $\N$ maps some $[m]$ onto itself and fixes the remaining vertices. This law is unique since the restrictions to $[n]$ determine the probabilities of all cylinder events. A directed cycle would already occur in one of these finite restrictions. It follows by countable additivity that the extension is almost surely acyclic.

Once the agent has specified a prior over graphs, she
has also assigned a probability to every measurable
statement about the causal structure of her environment.
We will be particularly interested in those statements
to which the agent has assigned probability one, possibly
without having considered them when specifying her prior.

\begin{definition}[What a prior imposes]\label{def:commitment}
A \emph{structural claim} is a measurable set $\mathcal E$ of graphs, such as
$\{G : i\anc{G}j\}$. A prior $\Pi$ \emph{imposes} $\mathcal E$ if $\Pi(\mathcal E)=1$.
\end{definition}

If $\Pi(\mathcal E)=1$, then $\Pi(\mathcal E\mid d)=1$ for any posterior absolutely continuous with respect to $\Pi$. This includes an ordinary likelihood update with finite, strictly positive marginal likelihood. More generally, for a fixed $\mathcal E$ and a regular conditional posterior under a joint model,
\[
 \int \Pi(\mathcal E^c\mid z)\,P_{\data}(dz)=\Pi(\mathcal E^c)=0.
\]
Thus the claim holds for prior-predictive almost every data set.
The joint law alone need not determine a posterior at an exceptional
data value.

Let us go back to our example. We will denote by $C$ the event
that $\induced{G}{\{X,T,Y\}}$ consists of the two edges
$X\dedge T$ and $T\dedge Y$ only. Also, denote by $B$ the event
that $X$ is an ancestor of $Y$ and every directed path going from
$X$ to $Y$ passes through $T$. According to \cref{def:projection},
\[
 B=\{X\dedge Y\in\proj{\{X,Y\}}(G),\
         X\dedge Y\notin\proj{\{X,T,Y\}}(G)\}.
\]
Thus, in order to answer the question posed in the introduction,
we need to find the probability that an arrow disappears from the
latent projection when an additional variable is measured. Measuring
a variable means including it in the measured set. We do not
condition on any of its possible values.

\subsection{Related work}\label{sec:related}
In Bayesian structure learning a probability distribution is
usually assigned to the possible DAGs over a fixed set of
variables \citep{heckerman1995learning,friedman2003being}.
\citet[Sec.~3.4]{claassen2012bayesian} consider the problem of
assigning consistent prior probabilities to structures of different
sizes. They point out that a uniform distribution at each size
may fail to satisfy this requirement and propose obtaining the
distribution for a smaller set of variables by marginalizing
larger structures. They consider maximal ancestral graphs. In
the projections we consider, $i\dedge j$ and $i\bedge j$ may
both be present.

Given several graphs over different sets of variables,
\citet[Def.~6]{faller2024self} consider the problem of finding
a single DAG having these graphs as its latent projections.
\citet{gresele2022causal} study the existence of a joint causal
model consistent with the counterfactuals of the marginal models,
and \citet{jahn2026evaluating} study the compatibility of bivariate
causal statements in a given system. In our case we are given
probability distributions over graphs. As we will show in
\cref{ex:path}, even if for each finite collection of such
distributions we can find a random DAG giving rise to all of
them by projection, there may be no random DAG on $\N$ giving
rise to the whole family.

For a finite DAG $D$ and $V\subset V'$, we have that
\[
  \proj{V}(D)=\proj{V}\bigl(\proj{V'}(D)\bigr),
\]
where the second projection is applied to a mixed graph
\citep[Def.~5.7 and Prop.~5.8]{bongers2021foundations}.
In the example of smoking, if $D$ is the three-variable chain,
$V'=\{X,T,Y\}$ and $V=\{X,Y\}$, the second projection supplies
the arrow from $X$ to $Y$. Simply deleting $T$ would leave us
with two isolated vertices. Our main result concerns the
possibility of obtaining the projection onto $V$ by restricting
the projection onto $V'$.

\citet{borboudakis2013scoring} use the agent's beliefs about paths
in order to specify a prior over graphs. We are interested in
finding out what the agent already believes about the existence
of paths once she has specified a prior. For this purpose we will
make use of exchangeable random DAGs \citep{cai2016priors}. Other
assumptions which have been used in modeling causal structures
include sparsity, as in the Indian chefs process
\citep{dallaire2020indian}, and invariance under translations in
time, as in the projection of time series graphs
\citep{wahl2023projecting}. We will discuss the related work on
identification and Bayesian learning in \cref{sec:finite}.

\section{Latent projections of exchangeable DAGs}\label{sec:dense}
\subsection{Invariance under an enlargement of the measured set}\label{sec:enlargement}
Suppose the agent has measured the variables in $V$ and now
decides to measure those in $V'\setminus V$, with $V'$ finite.
In order to see what happens to the edges among the vertices of
$V$, we can delete the newly measured vertices from the original
DAG before projecting onto $V$. Deletion can only remove paths.
Now, if we can relabel the remaining vertices so as to recover
the original law while fixing $V$, each edge has the same
probability of being present before and after deletion. Since no
edge can be added, the probability of losing any of them is zero.

\begin{theorem}[Invariance under enlargement]\label{thm:invariance}
Let $G$ be an exchangeable random DAG on $\N$. Almost surely, for every
pair of finite sets $V\subset V'\subset\N$,
\[
    \proj{V}(G)=\induced{\proj{V'}(G)}{V}.
\]
Consequently, for every finite $V$ and distinct $i,j\in V$, the projection
$\proj{V}(G)$ contains $i\dedge j$ if and only if $i\anc{G}j$.
\end{theorem}

\begin{proof}
Fix $V\subset V'$ and write $F=V'\setminus V$. Let $G-F$ be the graph
obtained by deleting the vertices in $F$. A path giving an edge between
vertices of $V$ in $\proj{V'}(G)$ must avoid $F$. For a bidirected edge,
the latent common ancestor and both branches must also avoid $F$. Thus
\[
   \induced{\proj{V'}(G)}{V}=\proj{V}(G-F)\subseteq\proj{V}(G).
\]
The inclusion holds for each kind of edge, since deleting vertices can
only remove paths.

Choose a bijection from $\N$ onto $\N\setminus F$ which fixes $V$.
Exchangeability gives the relabeled graph $G-F$ the same law as $G$, since on each finite list of vertices the bijection agrees with a finite permutation. It follows that the two graphs in the inclusion have the same law. Each edge indicator in the smaller graph is bounded by the corresponding indicator in the larger one and has the same expectation. The indicators therefore agree almost surely. There are only countably many choices of $V,V'$, so the equality holds simultaneously for all of them.

Finally, on the set $\{i,j\}$ every directed path from $i$ to $j$ has all its intermediate vertices outside the measured set. Thus the projected arrow is present exactly when $i\anc{G}j$. By the equality just proved, this remains true on every finite $V$ containing $i,j$.
\end{proof}

Taking $V=\{X,Y\}$ and $V'=\{X,T,Y\}$ in \cref{thm:invariance}
we obtain $\Pi(B)=0$. If we assume full support under restriction,
then $\Pi(C)>0$ and $\Pi(B\mid C)=0$. Since on $C$ there exists a
directed path from $X$ to $Y$, we have that
\begin{equation}\label{eq:chain-intro}
 \Pi\bigl(\text{some directed path from $X$ to $Y$ avoids $T$}\mid C\bigr)=1 .
\end{equation}
Now, by the information available to the agent, $X\dedge Y$ does
not belong to $G$. Therefore at least one vertex outside $\{X,T,Y\}$
must be an intermediate vertex of such a path. Also, if the agent
were to consider the directed part of the projection onto the threevariables, the probability of obtaining exactly the chain would be zero. Having the two projected arrows $X\dedge T$ and $T\dedge Y$ implies that $X$ is an ancestor of $Y$ and, by the same theorem, the projected arrow $X\dedge Y$ must be present almost surely.

Before the agent specified her prior, we could have asked
her what probability she wished to assign to $B$ given
$C$. Interestingly enough, by requiring exchangeability
over a countably infinite collection of potential variables
she has already answered this question, provided that she
assigns positive probability to $C$. Her answer must be
the same regardless of which particular prior satisfying
these requirements she chooses.

\begin{figure}[htbp]
\centering
\begin{tikzpicture}[x=1cm,y=1cm,>=Stealth,
  vertex/.style={circle,draw,fill=white,inner sep=1.5pt,minimum size=5.8mm},
  link/.style={->,line width=.65pt},
  extra/.style={link,draw=teal!75!black,line width=.95pt},
  head/.style={font=\small}]
\foreach \x/\lab in {0/{(a) Only the path through $T$},6.25/{(b) A second path through $U$}}{
 \begin{scope}[xshift=\x cm]
 \node[head] at (0,1.7) {\lab};
 \node[vertex] (x) at (-1.8,0) {$X$};
 \node[vertex] (y) at (1.8,0) {$Y$};
 \node[vertex] (t) at (0,.97) {$T$};
 \draw[link] (x)--(t); \draw[link] (t)--(y);
 \ifdim\x pt>0pt
   \node[vertex,dashed,draw=teal!75!black] (u) at (0,-.97) {$U$};
   \draw[extra] (x)--(u); \draw[extra] (u)--(y);
 \fi
 \end{scope}
}
\end{tikzpicture}
\caption{Smoking ($X$), tar deposits ($T$) and lung cancer ($Y$).
Both DAGs have the same restriction to $\{X,T,Y\}$ and both give
$X\dedge Y$ when only $X,Y$ are measured. Measuring $T$ removes
this arrow in (a). In (b) the unmeasured variable $U$ supplies
another path. These are finite illustrations. Equation~\eqref{eq:chain-intro}
does not specify any particular $U$.}
\label{fig:tar}
\end{figure}
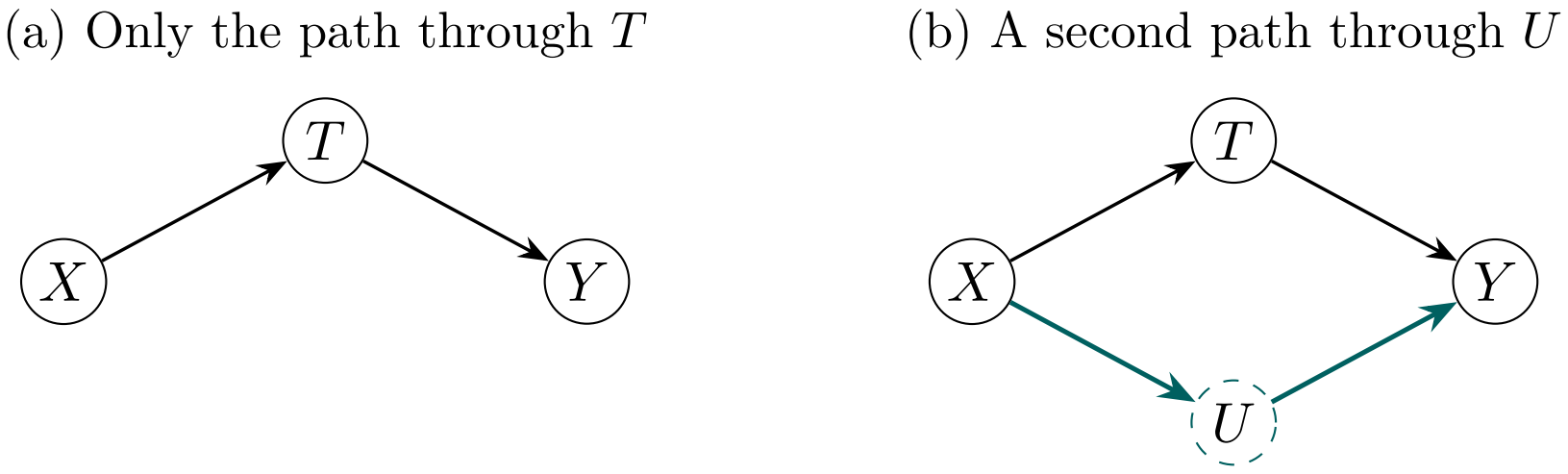

The two graphs in \cref{fig:tar} illustrate why the
information $C$ alone would leave the question open in
a finite system.

Full support suffices to give $\Pi(C)>0$. This last inequality
is all we need in order to condition on $C$. The
probability assigned to $B$ is zero for every exchangeable prior
over DAGs on $\N$. In particular, if $\Pi_d$ is a posterior
distribution absolutely continuous with respect to $\Pi$, then
\[
  \Pi_d(B)=0,\qquad
  \Pi_d(B\mid C)=0\quad\text{whenever }\Pi_d(C)>0 .
\]
The agent may have acquired information distinguishing $T$ from
the other variables, so her posterior distribution may have lost
the exchangeability property. The above equalities follow from
absolute continuity.

\begin{notegraph}[Invariance under increasing injections]
For $0<p<1$, let $\Pi_{\rm nat}$ include each arrow $i\dedge j$,
$i<j$, independently with probability $p$, and allow no other
arrows. The transitive closure of each restriction to $[n]$ is
a random graph order \citep{bollobas1997structure}. The original
array has the same law on every increasing subsequence of $\N$
(\emph{spreadability}, cf.\ \citealt{austin2008exchangeable}),
since the selected forward edges are still independent Bernoulli
trials with parameter $p$. Exchanging $1$ and $2$ changes the
probability of $1\dedge 2$ from $p$ to zero. Take $X=1$, $T=2$ and $Y=3$. The only
possible intermediate vertex is $2$, so
\[
 \Pi_{\rm nat}(B)=\Pi_{\rm nat}(C)=p^2(1-p),\qquad
 \Pi_{\rm nat}(B\mid C)=1.
\]
No increasing injection fixing $1$ and $3$ can omit $2$ from
its image. This is where the relabeling in the proof fails.

Even full support under restriction can be retained. Mix
$\Pi_{\rm nat}$ with any exchangeable prior $\Pi$ having this
support. For $0<q<1$ the law $q\Pi_{\rm nat}+(1-q)\Pi$ is still
invariant under increasing injections and gives $B$ probability
$q p^2(1-p)>0$. In fact, writing $\Pi_q$ for this mixture,
\[
 \Pi_q(B\mid C)=\frac{q p^2(1-p)}{q p^2(1-p)+(1-q)\Pi(C)}>0.
\]
Thus this weaker symmetry does not suffice.
In \cref{prop:declared-types} we give another symmetry under
which the required relabeling is possible.
\end{notegraph}

\subsection{Ancestry and common ancestors}
In order to decide whether $i\bedge j$ belongs to the projection,
one might look for a common ancestor $k$ of $i$ and $j$ in $G$.
There is a difficulty with this procedure since $k$ may itself
be measured or a path from $k$ to $j$ may go through $i$. We
show that, under the same assumptions, the existence of a common
ancestor suffices.

\begin{corollary}[The ancestral order determines the projections]\label{cor:ancestral-order}
Let $G$ be an exchangeable random DAG on $\N$. Almost surely, for
every finite $V\subset\N$ and all distinct $i,j\in V$,
\begin{align*}
  i\dedge j\in\proj{V}(G)
    &\iff i\anc{G}j,\\
  i\bedge j\in\proj{V}(G)
    &\iff \text{some } k\in\N \text{ satisfies }
          k\anc{G}i \text{ and } k\anc{G}j.
\end{align*}
In particular, $\projdir{V}(G)$ is transitively closed for every
finite $V$, simultaneously.
\end{corollary}

\begin{proof}
Work on the event of probability one in \cref{thm:invariance}, which
already gives the first equivalence. Since ancestry in $G$ is
transitive, so is the projected arrow relation. If $i\bedge j\in\proj{V}(G)$,
the latent vertex in \cref{def:projection} is an ancestor of both.

Conversely, let $k$ be any common ancestor of $i$ and $j$. In the
projection onto $\{k,i,j\}$ we have both $k\dedge i$ and $k\dedge j$
by the first equivalence. Thus there is a path in $G$ from $k$ to $i$
which avoids $j$, and one from $k$ to $j$ which avoids $i$. When only
$i$ and $j$ are measured, $k$ and the two paths give
$i\bedge j\in\proj{\{i,j\}}(G)$. By \cref{thm:invariance} this edge
is present in $\proj{V}(G)$ for every finite $V$ containing $i,j$.
\end{proof}

If $k\in V$, some other common ancestor outside $V$ must therefore
supply the edge. In particular, if $i$ is an ancestor of $j$ and $i$
itself has a parent, the projection contains both $i\dedge j$ and
$i\bedge j$. To see this, take the parent of $i$ as $k$. The path
from $k$ to $j$ through $i$ would not by itself give the bidirected
edge. The proof explains why there must be another path.

There are two consequences for the graphical criteria of
\citet{pearl2009causality}. Fix $X,Y$ and take any finite set $Z$
disjoint from $\{X,Y\}$. Apply \cref{cor:ancestral-order} to
$V=\{X,Y\}\cup Z$. If $X$ is an ancestor of $Y$, the projected
arrow gives a directed path avoiding $Z$. Thus $Z$ fails the first
condition of the front-door criterion. If $X$ and $Y$ have a
common ancestor, the bidirected edge gives two latent paths to
the endpoints. Starting at their last common vertex we obtain a
path entering $X$ and $Y$, with no collider and no vertex in $Z$.
This back-door path is open given $Z$. Both conclusions hold
simultaneously for all such $Z$, almost surely.

These are statements about paths. We will consider interventions
in finite systems in \cref{sec:finite}. Failure of either criterion
by itself does not establish that a causal effect is unidentified.

\begin{corollary}[Comparability and saturation]\label{cor:total-order}
Let $G$ be an exchangeable random DAG on $\N$. Almost surely, the
following statements are equivalent.
\begin{enumerate}[label=(\alph*)]
  \item The ancestral order of $G$ is total.
  \item $\proj{V}(G)$ is saturated for every finite $V\subset\N$.
\end{enumerate}
\end{corollary}

\begin{proof}
For each $i\in\N$, let $\mathcal L_i$ be the event that $i$ is an ancestor
of every other vertex. These events are disjoint and, by
exchangeability, have the same probability. Hence each has probability
zero, and almost surely none occurs.

Work on the event of probability one where none of the $\mathcal L_i$
occurs and \cref{cor:ancestral-order} holds. If the order is total,
it has no least element. Given $i\anc{G}j$, choose $k\anc{G}i$. By transitivity
$k\anc{G}j$, so \cref{cor:ancestral-order} gives both edges in every
finite projection containing $i,j$. Conversely, saturation on each
two-element set gives comparability of every pair.
\end{proof}

The quantifier over $V$ matters. Knowing the order among the variables
in one finite set need not tell the agent whether they have an ancestor
in common. For example, a source and its child are comparable
and have no common ancestor. For a pair in which the earlier vertex
has a parent, the same two-vertex order comes with a bidirected edge almost
surely under exchangeability. The order in \cref{cor:ancestral-order} is
the order on \emph{all} the potential variables.

\subsection{Partial exchangeability}\label{sec:declared-types}
Suppose that the agent has some information about the variables
before assigning her prior. For instance, she may consider that
some variables are of the same type and require exchangeability
only within each type. We consider the following form of partial
exchangeability \citep{definetti1938condition}. The classification
is given to the agent in advance.

\begin{proposition}[Declared types]\label{prop:declared-types}
Let the vertex set $\N$ be divided into finitely many classes, and let $G$
be a random DAG on $\N$ whose law is invariant under the finite
permutations of $\N$ which preserve the classes. Almost surely, for all
finite $V\subset V'\subset\N$ such that every vertex of $V'\setminus V$
belongs to an infinite class,
\[
    \proj{V}(G)=\induced{\proj{V'}(G)}{V}.
\]
In particular, if every class is infinite, the conclusions of
\cref{thm:invariance} hold.
\end{proposition}

\begin{proof}
Write $F=V'\setminus V$. The first paragraph of the proof of
\cref{thm:invariance} does not use exchangeability. For the second one we
need a bijection $\varphi$ from $\N$ onto $\N\setminus F$ which fixes $V$
and maps each class onto itself minus $F$. On a class which does not meet
$F$ we take the identity. A class which meets $F$ is infinite, so that
the class minus $V$ and the class minus $V'$ are both countably infinite.
We map the first onto the second and fix the vertices of $V$ in the
class. On each finite list of vertices, $\varphi$ agrees with a finite
permutation which preserves the classes, since within each class a
bijection between two finite sets of the same size extends to a
permutation of their union. The rest of the proof of \cref{thm:invariance}
applies without change.
\end{proof}

The assumption on $V'\setminus V$ cannot be dropped.

\begin{example}[A unique mediator]\label{ex:unique-mediator}
Divide $\N$ into two infinite classes $\mathcal I$ and $\mathcal J$ and a class $\{t\}$ with
a single vertex. Let $G$ contain the edges $a\dedge t$ and $t\dedge b$ for
all $a\in \mathcal I$ and $b\in \mathcal J$, and no other edge. The law of $G$ is a point
mass, and it is invariant under the permutations which preserve the
classes. For $s\in \mathcal I$ and $c\in \mathcal J$, the projection $\proj{\{s,c\}}(G)$
contains $s\dedge c$, through $t$, whereas
$\induced{\proj{\{s,t,c\}}(G)}{\{s,c\}}$ is empty. If $s$, $t$ and $c$ are
smoking, tar and cancer, measuring tar removes the arrow from smoking to
cancer with probability one, although smoking and cancer belong to
infinite classes.
\end{example}

An agent who declares tar to be the only variable of its kind can thus
give positive probability to the hypothesis that smoking is an ancestor
of cancer and that every directed path from smoking to cancer passes
through tar. Under a prior invariant within declared types, each with
infinitely many members, this hypothesis has probability zero.

The information provided by a classification of the variables
can also be used to restrict the direction of an arrow, as is
done in causal discovery with tiered background knowledge
\citep{andrews2020completeness}. In \cref{prop:declared-types}
we only specify which permutations leave the distribution unchanged.

\section{Prior distributions over DAGs and their latent projections}\label{sec:kernels}
In the previous section we have seen that every
exchangeable prior over DAGs on $\N$ imposes, in the
sense of \cref{def:commitment}, the same restriction
regarding the possibility of removing an edge by
measuring additional variables.

Suppose now that two agents have chosen different
exchangeable priors, both having full support under
restriction. Would they also agree on the probability
that two given variables have a common ancestor?

For instance, what probability does the agent assign to
two given variables having a common ancestor? Would two
agents who require exchangeability and full support under
restriction necessarily agree on this probability?

In order to answer these questions we will make use of
a representation of exchangeable arrays. We will then
consider two priors satisfying both requirements.

\subsection{A representation of the prior}
Consider the array $A$ of \cref{sec:prelim-exchangeability}. By the
Aldous--Hoover theorem
\citep{aldous1981representations,hoover1979relations,kallenberg2005probabilistic},
$A$ is exchangeable if and only if it has the same law as
$\bigl(f(\alpha,U_i,U_j,U_{\{i,j\}})\bigr)$ for some measurable $f$, where
$\alpha$, the $U_i$ and the $U_{\{i,j\}}$ are i.i.d.\ uniform on $[0,1]$. As a
consequence, conditionally on $\alpha$, an exchangeable random graph is either
almost surely empty or dense, with a number of edges in $[n]$ of order $n^2$
\citep{orbanz2015bayesian}. We describe exchangeable random DAGs through
kernels.

\begin{definition}[Kernel]\label{def:kernel}
A \emph{kernel} is a measurable $W\colon[0,1]^2\to[0,1]$ with
$W(x,y)+W(y,x)\le1$. The random directed graph $G_W$ on $\N$
\emph{generated} by $W$ is obtained by drawing labels $U_i\iid\Unif[0,1]$,
$i\in\N$, and then, independently for each pair $\{i,j\}$, including
$i\dedge j$ with probability $W(U_i,U_j)$, $j\dedge i$ with probability
$W(U_j,U_i)$, and no edge otherwise. The kernel is \emph{order-compatible} if
$W(x,y)=0$ whenever $x\ge y$.
\end{definition}

Every $G_W$ is exchangeable, since the labels are i.i.d., and it is almost
surely acyclic when $W$ is order-compatible, since then every edge points from a
smaller to a larger label. Conversely, let $G$ be an exchangeable random DAG,
represented by $f$ as above. Given $\alpha$ and the labels, the pairs
$(A_{ij},A_{ji})$ are independent across pairs $\{i,j\}$, and
$A_{ij}A_{ji}=0$ almost surely, since $G$ has no cycles of length two. Hence,
conditionally on $\alpha$, $G$ has the law of $G_W$ with
$W(x,y)=\int_0^1f(\alpha,x,y,z)\,dz$, modified on a null set so that
$W(x,y)+W(y,x)\le1$. Thus every exchangeable random DAG is a mixture of random DAGs
generated by kernels. Our projection argument does not require an
order-compatible representation. For random partial orders such a
representation is available \citep{hladky2015poset}.

The canonical example is the order-compatible kernel
$\Wp(x,y)=p\,\ind\{x<y\}$, with $p\in(0,1]$. Kernels of the form
$\beta_{\tau(x)\tau(y)}\,\ind\{x<y\}$, with $\tau\colon[0,1]\to[m]$ measurable and
$\beta\in[0,1]^{m\times m}$, describe vertices of $m$ types, $\tau(U_i)$ being the
type of vertex $i$. In this case the classification itself is random.

\begin{lemma}[Numbers of parents and children]\label{lem:degrees}
Let $G$ be an exchangeable random DAG on $\N$. Almost surely, each
vertex has either no children or infinitely many children. The same
holds for parents.
\end{lemma}

\begin{proof}
Fix $k$ and a positive integer $m$. All $m$-element subsets of
$\N\setminus\{k\}$ have the same probability of being the set of
children of $k$, since we can permute their elements while fixing
$k$. The collection of these sets is countably infinite and the events
are disjoint. Each event therefore has probability zero. Taking the
union over the sets, $m$ and $k$ proves the assertion. Reverse the
arrows to obtain the result for parents.
\end{proof}

For a given kernel $W$ and label $U_k=u$, the other vertices are
independently children of $k$ with probability $\int_0^1 W(u,z)\,dz$.
If the kernel is random we condition on it as well. For $\Wp$ the
probabilities of being a child and a parent of $k$ are $p(1-u)$
and $pu$, respectively. Both are positive for almost every $u$.

\subsection{The distribution of the latent projection}\label{sec:projection-law}
Given the representation above, we can first obtain the distribution
of the projection for a fixed kernel $W$ and then integrate with
respect to the distribution of the kernel. In what follows we assume
that $G=G_W$ is almost surely acyclic.

Write $W^{(1)}=W$ and, for $m\geq1$, let
\[
 W^{(m+1)}(u,v)=\int_0^1 W^{(m)}(u,z)W(z,v)\,dz.
\]
Given the labels $u,v$ of $i,j$, the probability that $m-1$ other
specified distinct vertices, in a given order, form a directed path from $i$ to
$j$ is $W^{(m)}(u,v)$. Put
\[
 \Rdir=\{(u,v): W^{(m)}(u,v)>0\text{ for some }m\geq2\},
 \qquad
 K_W(u,v)=
 \begin{cases}
   1 & \text{if } (u,v)\in\Rdir,\\
   W(u,v) & \text{otherwise}.
 \end{cases}
\]
The distinction between one edge and a longer path is important. There
is only one opportunity for the edge $i\dedge j$ to occur in $G$.
For a path with at least one intermediate vertex there are infinitely
many disjoint choices of the intermediate vertices. We shall see that
$K_W(u,v)$ is the conditional probability that $i$ is an ancestor of $j$.
\citet{cai2016priors} also discuss representing the transitive
closure by a digraphon.
To ask whether $i$ and $j$ have an ancestor in common, put
\[
 \Rbi=\left\{(u,v):\int_0^1 K_W(z,u)K_W(z,v)\,dz>0\right\}.
\]

\begin{theorem}[Law of the latent projection]\label{thm:projection-law}
Let $G=G_W$ be almost surely acyclic. Almost surely, for every finite
$V\subset\N$ and all distinct $i,j\in V$,
\begin{enumerate}[label=(\alph*)]
  \item $i\dedge j\in\proj{V}(G)$ if and only if
        $i\dedge j\in G$ or $(U_i,U_j)\in\Rdir$,
  \item $i\bedge j\in\proj{V}(G)$ if and only if $(U_i,U_j)\in\Rbi$.
\end{enumerate}
Given the labels of $V$, the directed part has the law generated by
$K_W$ on $V$, and the bidirected part is determined by the labels.
\end{theorem}

\begin{proof}
Fix $i,j$ and condition on $U_i=u,U_j=v$. If $W^{(m)}(u,v)=q>0$ for
some $m\geq2$, choose infinitely many pairwise disjoint ordered
$(m-1)$-tuples outside $\{i,j\}$. The events that these tuples form
paths from $i$ to $j$ are conditionally independent, since they use
disjoint sets of intermediate labels and disjoint unordered pairs of
vertices. The probability that the first $r$ tuples all fail is
$(1-q)^r$, which tends to zero. If $(u,v)\notin\Rdir$, each possible
path of length at least two has probability zero and there are only
countably many. Thus, almost surely, simultaneously for all $i\ne j$,
\begin{equation}\label{eq:ancestry-kernel}
 i\anc{G}j
 \quad\Longleftrightarrow\quad
 (U_i,U_j)\in\Rdir\ \text{ or }\ i\dedge j\in G.
\end{equation}
Part (a) follows from \cref{cor:ancestral-order}.

Given all the labels, the right side of \eqref{eq:ancestry-kernel}
uses at most the random choice for the pair $\{i,j\}$. The ancestral
relations on distinct unordered pairs are therefore conditionally
independent. For each pair the two directions are mutually exclusive
by acyclicity and have probabilities $K_W(U_i,U_j)$ and
$K_W(U_j,U_i)$. In particular their sum is at most one almost
everywhere, and we may modify $K_W$ on a null set to make it a kernel.
For pairs in $V$ these probabilities depend only on the labels of $V$,
so the same description holds given just those labels.

Now condition again on $U_i=u,U_j=v$. By \eqref{eq:ancestry-kernel},
a given $k\notin\{i,j\}$ is an ancestor of both with probability
\[
 \int_0^1 K_W(z,u)K_W(z,v)\,dz.
\]
Indeed, given $U_k=z$ the two relations use different unordered pairs.
For different $k$ the trials are independent given $u,v$, since each
uses only $U_k$ and the choices for $\{k,i\}$ and $\{k,j\}$. Thus a
common ancestor exists almost surely if the integral is positive,
and almost surely none exists if it vanishes. Taking all pairs at once
and applying \cref{cor:ancestral-order} gives (b).
\end{proof}

Equivalently, for almost every $(u,v)$, we have $(u,v)\in\Rbi$ if and only if
\[
 \int_0^1 W^{(a)}(z,u)W^{(b)}(z,v)\,dz>0
 \qquad\text{for some }a,b\geq1.
\]
Indeed, for almost every $(z,u)$, $K_W(z,u)>0$ precisely when
$W^{(a)}(z,u)>0$ for some $a\geq1$. The claim follows by Fubini's
theorem and countability of the choices of $a,b$. The two lengths
correspond to the two paths from a common ancestor.

\begin{corollary}[Saturation]\label{cor:saturation}
Let $G=G_W$ be almost surely acyclic. Then $\proj{V}(G)$ is saturated
for every finite $V$ with probability one if and only if
\[
 K_W(u,v)+K_W(v,u)=1\qquad\text{for almost every }(u,v).
\]
For an order-compatible $W$ this reduces to the requirement that for
almost every $u<v$, either $(u,v)\in\Rdir$ or $W(u,v)=1$.
\end{corollary}

\begin{proof}
The sum is the conditional probability that two vertices with labels
$u,v$ are comparable. It equals one almost everywhere if and only if
a given pair is comparable almost surely. There are countably many
pairs, so \cref{cor:total-order} gives the result. For an
order-compatible kernel $K_W(v,u)=0$ for almost every $u<v$.
\end{proof}

Thus we need only check comparability to decide whether saturation
holds almost surely. We still need the common ancestor calculation
to determine which pairs have a bidirected edge when the order is partial. Two
incomparable vertices, for instance, may have a parent in common.

\subsection{Two priors with full support under restriction}\label{sec:escape}\label{sec:prelim-priors}
Let us go back to the question regarding the beliefs
of the two agents mentioned at the beginning of this
section.

Consider first the kernel $\Wp$ with $0<p<1$. For $p=1/2$ we obtain the generic DAG digraphon of \citet{cai2016priors}. We introduce two distributions on finite DAGs in order to examine what is assumed when the agent chooses a prior on orderings.

\begin{definition}[Uniform and order priors]\label{def:baseline-priors}
For $n\ge2$, let $\PU_n$ be the uniform distribution on $\DAGs{[n]}$, and let
$\PO_n$ be the law of the DAG obtained by drawing a uniformly random ordering of
$[n]$ and then including each forward edge independently with probability $1/2$.
\end{definition}

The first distribution assigns the same probability to each DAG \citep{berger2012objective}. In the second
case we first assign equal probabilities to all orderings of the
variables. Since the labels $U_1,\ldots,U_n$ induce a uniform
ordering, $\PO_n$ is the restriction law under $W_{1/2}$.

\begin{lemma}\label{lem:order-prior}
Let $G$ be generated by $\Wp$, with $0<p\leq1$. For every $g\in\DAGs{[n]}$,
using $0^0=1$ when $p=1$,
\[
  \Prob\bigl(\induced{G}{[n]}=g\bigr)
  =\frac{\lin(g)}{n!}\,p^{|g|}(1-p)^{\binom{n}{2}-|g|}.
\]
In particular, $\PO_n(g)=\lin(g)/(n!\,2^{\binom{n}{2}})$, and $\PO_n$ coincides
with the prior implied by order-MCMC under a uniform prior on orders, a flat
modular prior on parent sets and no bound on the number of parents
\citep{friedman2003being,ellis2008learning}.
\end{lemma}

Hence $\PO_n(g)\propto\lin(g)$, which is the bias towards DAGs compatible with
many orders noted by \citet{ellis2008learning} and \citet{chen2015exact}.
Moreover, the family
$(\PO_n)_{n\ge2}$ is consistent under restriction, since it is the family of
restrictions of a single exchangeable random DAG.

For $\Wp$ with $0<p\leq1$ and $u<v$ we have
\[
 W_p^{(2)}(u,v)=p^2(v-u)>0.
\]
Hence $K_{W_p}(u,v)=\ind\{u<v\}$ almost everywhere. By
\cref{thm:projection-law,cor:saturation} the projected arrows give
the order of the labels and every pair also has a bidirected edge.
For $p<1$ every finite DAG has positive probability under restriction.

Let us return to the rule used by the agent in the introduction.
The law of $G_{W_{1/2}}$ gives all the restrictions $\PO_n$.
By uniqueness of the extension in \cref{sec:prelim-exchangeability},
any prior giving these restrictions for every $n$ has this same
law. The consequence for the agent is particularly simple. On
two variables she assigns probability $1/2$ to the empty
restriction, while she assigns probability zero to the empty
projection. Almost surely both kinds of edge are present in the
projection. This conclusion concerns the specified family of
priors. Other choices of parent set probabilities or a bound on
the number of parents would require a separate argument.

Suppose now that each variable belongs to one of two classes
and that a variable of one class cannot be a cause of a variable
of the other class. The following example shows that the agent
can make this assumption and still assign positive probability to
every finite DAG under restriction.

\begin{example}[Two halves]\label{ex:halves}
Divide $[0,1]$ into $[0,1/2)$ and $[1/2,1]$. Let $W(x,y)=\Wp(x,y)$
when $x,y$ belong to the same half and $W(x,y)=0$ otherwise, with
$0<p<1$. Every DAG on a finite $V$ still has positive
probability under restriction, since all the labels of $V$ may fall in one
half, where the restriction behaves as under $\Wp$ (\cref{lem:order-prior}).
As for $\Wp$, $W^{(2)}(u,v)>0$ and $\int_0^1W(z,u)\,W(z,v)\,dz>0$ for almost
every $u<v$ in the same half. Between the halves, $W^{(m)}$ vanishes for
every $m$, and so does every integral in the definition of $\Rbi$. By
\cref{thm:projection-law}, two measured variables are joined in the projection
both by a directed and by a bidirected edge if their labels lie in the same
half, and are not adjacent otherwise. Hence, for each nonempty finite $V$, $\proj{V}(G)$ is almost surely saturated if and
only if all the labels of $V$ lie in the same half, which happens with
probability $2^{1-|V|}$.
\end{example}

Thus, for two given variables, the probabilities which the agent
assigns under each prior are given in the following table.
In the last row $T$ denotes a third variable.

\begin{center}
\begin{tabular}{@{}lcc@{}}
\toprule
Event in the projection & $\Wp$ & Two halves\\
\midrule
The pair has both kinds of edge & $1$ & $1/2$\\
The pair has neither kind of edge & $0$ & $1/2$\\
An arrow is present and is lost on measuring $T$ & $0$ & $0$\\
\bottomrule
\end{tabular}
\end{center}

Under the second prior the probability that both labels belong
to the same half is $1/2$. Conditional on their belonging to the
same half, the law within that half is the one given by $\Wp$ after rescaling. If the labels
belong to different halves there is no path joining them, nor can
they have a common ancestor. The last row follows in both cases
from \cref{thm:invariance}.

For comparison, consider a system consisting of just three
variables, all measured. Suppose we know that the DAG belongs to the Markov
equivalence class of $X\dedge Y\dedge Z$. The three DAGs in
this class have the same skeleton and no v-structure
\citep{verma1990equivalence}. Only $X\dedge Y\dedge Z$ makes $X$
an ancestor of $Z$. Given the class, $\PU_3$ assigns this event
probability $1/3$. Under $\PO_3$ the two chains admit one ordering
each and the fork $X\leftarrow Y\dedge Z$ admits two, giving
$1/4$ by \cref{lem:order-prior}. These probabilities persist within
the class if the marginal likelihood takes the same finite positive
value on all three graphs \citep{heckerman1995learning}.
Further comparisons are given in \cref{tab:ancestry}.

\subsection{Causal relations among variables of different types}
An agent may use a random classification of the variables as in
relational models \citep{kemp2006learning}. In the previous example
the prior assigns probability zero to an edge between the two
classes. We give another example in which the only possible arrows
go from one class to the other.

\begin{example}[Latent types]\label{ex:bipartite}
Let $W(x,y)=p\,\ind\{x<1/2\le y\}$ with $0<p\le1$. Every vertex is either a source or a
sink. Then $W^{(m)}\equiv0$ for $m\ge2$, so that $\Rdir=\emptyset$, and
$\Rbi=[1/2,1]^2$. By \cref{thm:projection-law}, a source and a sink are joined
in the projection only by a direct edge, with probability $p$, and there is
no bidirected edge between them. Two sources are never adjacent. Two sinks
share a latent parent almost surely and are never joined by a directed edge.
The prior remains exchangeable because the types are assigned at random.
In choosing the kernel the agent has already decided that no variable can
be an ancestor of another of its own type.
\end{example}

Suppose we distinguish several types of variables and use an
order-compatible kernel $W$. If
$W>0$ almost everywhere on $\{u<v\}$, then, for almost every $u<v$,
$W^{(2)}(u,v)=\int_u^vW(u,z)\,W(z,v)\,dz>0$ and
$\int_0^uW(z,u)\,W(z,v)\,dz>0$, so that the projection is saturated by
\cref{cor:saturation}, regardless of the number of types. In order to avoid
saturation in this case, the agent has to assign zero probability
to an arrow for a set of ordered pairs $u<v$ of positive measure.

Consider, for example, the ordered block model of
\citet[Eqs.~(1)--(3)]{mansinghka2006structured}. In their finite model
a Chinese restaurant process partitions the variables, the classes
are ordered uniformly and each forward class pair receives a beta
edge probability. Every directed path moves strictly forward in the order of
the classes. Thus, even after marginalization, there can be no arrow
between two members of the same class. A parent from an earlier class
may supply a bidirected edge between two members of the same class.
Thus an agent can exclude ancestry within a class while allowing
latent common causes. This observation follows from the finite model
itself, without an assumption about how to extend the prior to $\N$.

Consider again the prior given in
\cref{ex:bipartite}. Two given variables are both sinks, and hence
joined by a bidirected edge, with probability $1/4$. Also, for an exchangeable random graph generated by a fixed kernel, the frequencies of
finite subgraphs among $n$ vertices converge almost surely to values determined
by the kernel \citep{diaconis2008graph,orbanz2015bayesian}. In
\cref{ex:bipartite}, for instance, the agent assigns probability
one to the event that the proportion of sinks among the first $n$
vertices converges to $1/2$. She is also certain that no variable
is an ancestor of another of its own type. She has made both
judgments before obtaining any data.

The agent may also be uncertain about the kernel.
A mixture imposes a given claim precisely when almost every component
does. Mixing can therefore relax a restriction specific to one kernel.
It cannot give positive probability to the loss of a projected arrow
upon measuring $T$, since \cref{thm:invariance} holds in every
exchangeable component.

\section{The case of a finite number of unmeasured variables}\label{sec:systems}
\subsection{Finite systems}\label{sec:prelim-infinite}
An agent may wish to consider a countably infinite
collection of potential variables simply because she
does not know in advance how many variables she will
eventually be interested in measuring. As we have seen,
assuming exchangeability over such a collection has
consequences for her prior beliefs about the causal
structure of her environment.

One may then ask what would happen if the agent
considered a large but finite number of variables.
For instance, how many unmeasured variables would be
required for the agent to assign a small probability
to the event that measuring tar deposits removes the
arrow from smoking to lung cancer?
 
There is a second reason for considering finite systems.
If the agent is interested in performing an intervention,
she must specify how each variable is obtained given the
values of its parents. Usually, one starts with the variables
having no parents and proceeds in a topological order.
For the prior given by $\Wp$ we have the following difficulty
in carrying out such a procedure on $G$.

\begin{lemma}[No roots]\label{lem:no-roots}
Let $G$ be generated by $\Wp$, with $p\in(0,1]$. Almost surely, every vertex
of $G$ has infinitely many parents, and for every vertex $i$ there are
distinct vertices $i=k_0,k_1,k_2,\dots$ such that $k_{m+1}\dedge k_m$ in $G$
for every $m$.
\end{lemma}

\begin{proof}
Given $U_i=u>0$, the probability that none of $m$ other vertices
is a parent of $i$ is $(1-pu)^m$, which tends to zero. By
\cref{lem:degrees} and countability, almost surely every vertex
has infinitely many parents. Choosing a
parent $k_{m+1}$ of $k_m$ for each $m$ gives the sequence, whose vertices are
distinct because their labels decrease.
\end{proof}

The same argument applies to any order-compatible kernel for
which $\int_0^vW(z,v)\,dz>0$ for almost every $v$. In order to
define interventions on the infinite graph one would need a
theory of causal models with infinitely many variables
\citep{peters2025unifying}. In this work we will specify causal
mechanisms only for finite systems.

For a finite set $S\subset\N$ we consider a system whose causal
graph is $\induced{G}{S}$. Suppose that the variables in
$V\subseteq S$ are measured and those in $S\setminus V$ are
unmeasured. The agent obtains a graph over $V$ by taking
$\proj{V}(\induced{G}{S})$. We show first that for any given $V$
there is a finite set of additional vertices which suffices to
obtain the projection of the infinite graph onto $V$. We refer to
these vertices as witnesses.

\begin{lemma}[Finite witnesses]\label{lem:finite-witness}
Let $G$ be a DAG on a countable set $\bar V$, and let $V\subset\bar V$ be
finite. For every finite $\Lambda\subset\bar V\setminus V$,
$\proj{V}(\induced{G}{V\cup\Lambda})\subseteq\proj{V}(G)$. Moreover, there
is a finite $\Lambda_0\subset\bar V\setminus V$ such that
$\proj{V}(\induced{G}{V\cup\Lambda})=\proj{V}(G)$ for every finite $\Lambda$
with $\Lambda_0\subseteq\Lambda\subset\bar V\setminus V$.
\end{lemma}

\begin{proof}
A latent path of $\induced{G}{V\cup\Lambda}$ is a latent path of $G$, which
gives the inclusion. Each of the finitely many edges of $\proj{V}(G)$ is given
by a latent path, or by a vertex and two latent paths, and these contain
finitely many vertices outside $V$. Let $\Lambda_0$ be the set of all of them.
If $\Lambda\supseteq\Lambda_0$, every edge of $\proj{V}(G)$ is also given by
paths of $\induced{G}{V\cup\Lambda}$, and the inclusion is an equality.
\end{proof}

Thus every finite system which contains $V$ and the witnesses in
$\Lambda_0$ gives the same graph over $V$. The witnesses may depend on
$G$ and $V$. \Cref{cor:finite-systems} applies this observation when the
agent enlarges the measured set.

\Cref{thm:invariance} concerns an infinite graph. Suppose that the
agent can measure at most $r$ more variables in a finite system.
Can we find a single set of witnesses which works whatever variables
she chooses, even if she measures some of the witnesses themselves?

\begin{corollary}[Invariance in finite systems]\label{cor:finite-systems}
Let $G$ be an exchangeable random DAG on $\N$. Almost surely, for every
finite $V\subset\N$ and every integer $r\geq1$, there is a finite
$\Lambda\subset\N\setminus V$ such that, for every finite $S\supseteq V\cup \Lambda$
and every $F\subseteq S\setminus V$ with $|F|\leq r$,
\[
 \proj{V}(\induced{G}{S})
 =\induced{\proj{V\cup F}(\induced{G}{S})}{V}
 =\proj{V}(G).
\]
Under the assumptions of \cref{prop:declared-types} the same conclusion
holds for all such $F$ whose members belong to infinite classes.
\end{corollary}

\begin{proof}
Let $\mathcal I$ be the union of the infinite classes, taking $\mathcal I=\N$ under
full exchangeability. Work on the event of probability one on which
\cref{thm:invariance} or \cref{prop:declared-types} holds simultaneously
for all the indicated sets. Fix $V$ and $r$. For any finite
$K\subseteq \mathcal I\setminus V$, we have
\[
 \proj{V}(G-K)=\induced{\proj{V\cup K}(G)}{V}=\proj{V}(G).
\]
The first equality follows by inspecting the paths, as in the proof of
\cref{thm:invariance}. By \cref{lem:finite-witness} applied to $G-K$,
we can therefore witness every edge of $\proj{V}(G)$ with a finite
set of vertices outside $V\cup K$.

Choose such a set $\Lambda_0$ with $K=\emptyset$. Having chosen
$\Lambda_0,\dots,\Lambda_{\ell-1}$, choose $\Lambda_\ell$ with
$K=\mathcal I\cap(\Lambda_0\cup\cdots\cup \Lambda_{\ell-1})$. After $r+1$ choices the sets
$\Lambda_0\cap \mathcal I,\dots,\Lambda_r\cap \mathcal I$ are pairwise disjoint. Put
$\Lambda=\Lambda_0\cup\cdots\cup \Lambda_r$. Any eligible $F$ meets at most $r$ of
the $\Lambda_\ell$, so some $\Lambda_\ell$ is disjoint from $F$. For that $\ell$,
\[
 \proj{V}(G)
 =\proj{V}(\induced{G}{V\cup \Lambda_\ell})
 \subseteq\induced{\proj{V\cup F}(\induced{G}{S})}{V}
 \subseteq\proj{V}(\induced{G}{S})
 \subseteq\proj{V}(G).
\]
Indeed, all the paths supplied by $\Lambda_\ell$ are still available after
$F$ is measured. The remaining inclusions follow from the definition
of latent projection.
\end{proof}

For instance, take $V=\{X,Y\}$ and suppose $X$ is an ancestor
of $Y$. Once the finite system includes the witnesses for a given
$r$, no choice of at most $r$ mediators in that system intercepts
all directed paths from $X$ to $Y$. Likewise, if the two variables
have a common ancestor in $G$, every set of at most $r$ additional
variables leaves an open back-door path in these finite systems.
Here we have used the conclusion for all choices of $F$ under
full exchangeability. The existence of a finite set of witnesses
does not mean that an arbitrary finite restriction contains them.

The witnesses may depend on $G,V$ and $r$. They can be chosen before
the agent decides which variables to measure. Along any increasing
sequence of finite systems whose union is $\N$, the conclusion thus
holds eventually for all the permitted choices at once. A large
cardinality alone gives no such guarantee. We next ask what happens
when the vertices of the system are specified before $G$ is drawn.

\subsection{Probability of obtaining a saturated projection}\label{sec:finite-latent}

Fix disjoint sets $V,\Lambda\subset\N$ with $|V|=n\geq2$ and
$|\Lambda|=L\geq1$, and write $G_\Lambda=\induced{G}{V\cup\Lambda}$.
The agent measures $V$ and leaves $\Lambda$ unmeasured. How likely
is she to obtain the saturated projection of \cref{cor:saturation}
with only $L$ latent variables available?

\begin{corollary}[Probability of failure of saturation]\label{cor:finite-latent}
Let $G$ be generated by $\Wp$, with $0<p\leq1$. Then
\[
 \frac{n}{n+L}
 \ \leq\ \Prob\bigl(\proj{V}(G_\Lambda)\text{ is not saturated}\bigr)
 \ \leq\ \frac{n(n-1)(2-p)}{p^2(L+2)}.
\]
In particular, for fixed $n,p$ this probability is of order $1/L$.
\end{corollary}

\begin{proof}
With probability $n/(n+L)$ the earliest vertex is measured. It then
has no ancestor in $G_\Lambda$ and cannot share a latent common ancestor
with any other measured vertex. This lower bound holds for every
order-compatible kernel.

For the upper bound, take a pair of measured vertices with ordered
labels $u<v$. Given these labels, each latent vertex has probability
$p^2(v-u)$ of mediating a path of length two and probability $p^2u$
of being a parent of both vertices. The trials for distinct latent
vertices are independent. For the projected arrow to be absent, the
original edge must also be absent. Thus the conditional probabilities
of missing the arrow and the bidirected edge are at most
$(1-p)(1-p^2(v-u))^L$ and $(1-p^2u)^L$, respectively.

Both $v-u$ and $u$ have density $2(1-t)$ on $[0,1]$. For any $k\geq0$,
\begin{equation}\label{eq:finite-integral}
 I_k=2\int_0^1(1-t)(1-p^2t)^k\,dt
 \leq 2\int_0^1(1-p^2t)^{k+1}\,dt
 \leq \frac{2}{p^2(k+2)}.
\end{equation}
A union bound gives at most $(2-p)I_L$ for the pair and at most
$\binom n2(2-p)I_L$ for the whole projection.
\end{proof}

For $n=3$ and $p=1/2$, the upper bound is $36/(L+2)$
(\cref{tab:projection-sim}). The proof uses only paths of length at
most two. It also gives a sufficient condition for saturation with
probability tending to one when $n$ is fixed and $p$ varies with $L$,
namely $p^2L\to\infty$.

\subsection{Selection of an additional variable}\label{sec:measurement-choice}
Suppose that the agent has the possibility of measuring $r$ additional
variables. We first consider a set of $r$ variables specified before
the graph is drawn. For $r=1$ we will also calculate bounds for
the probability that among the $L$ variables there exists one
whose measurement removes a given arrow.

\begin{corollary}[Measuring a prespecified set]\label{cor:finite-invariance}
Under the assumptions of \cref{cor:finite-latent}, fix $F\subseteq\Lambda$
with $|F|=r$, $1\leq r\leq L$. Let $E$ be the event that measuring
$F$ removes an edge between vertices of $V$, that is,
$\induced{\proj{V\cup F}(G_\Lambda)}{V}\ne\proj{V}(G_\Lambda)$,
and let $E_{\dedge}$ be the event that a directed edge is removed.
With $d_{L,r}=r/\bigl((L+2)(L-r+2)\bigr)$,
\begin{align*}
  2p^2\,d_{L,r}
    &\le \Prob(E)
     \le \frac{2n(n-1)(2-p)}{p^2}\,d_{L,r},\\
  2(1-p)p^2\,d_{L,r}
    &\le \Prob(E_{\dedge})
     \le \frac{2n(n-1)(1-p)}{p^2}\,d_{L,r}.
\end{align*}
\end{corollary}

For fixed $n,p,r$, the probability of losing an edge is of order
$1/L^2$. The same holds for a directed edge when $p<1$. At $p=1$
every forward edge is already present in $G_\Lambda$ and only a
bidirected edge can be lost. The bounds also apply if the agent draws
$F$ independently of the graph and its labels, by conditioning on $F$.
The proof is in \cref{app:proofs}. For a comparison with simulations
see \cref{tab:invariance-sim}.

For the rest of this subsection take $V=\{i,j\}$ and $0<p<1$.
Throughout, measuring a variable moves it into the measured set.
It leaves the DAG intact and involves no intervention or conditioning
on the value of the newly measured variable.
For each $t\in\Lambda$ let $D_t$ be the event that measuring $t$ alone
removes the projected arrow between $i$ and $j$, in whichever direction
it points. Equivalently, there is a directed path between the two
vertices in $G_\Lambda$ and every such path passes through $t$.
Thus a path can remain in the DAG when the arrow disappears from the
projection. The total effect in any fixed causal Bayesian network on
that DAG is unchanged.

\begin{corollary}[Existence of a variable whose measurement removes the arrow]\label{cor:choice}
Let $D_*=\bigcup_{t\in\Lambda}D_t$. Then
\[
 \frac{2p^2(1-p)L}{(L+1)(L+2)}
 \ \leq\ \Prob(D_*)
 \leq\ \frac{4(1-p)L}{p^2(L+1)(L+2)}.
\]
For fixed $p$, $\Prob(D_*)$ is of order $1/L$, whereas $\Prob(D_t)$
for a prespecified $t$ is of order $1/L^2$.
\end{corollary}

\begin{proof}
Among the $\binom{L+2}{2}$ equally likely pairs of measured positions
in label order, exactly $L$ have just one latent vertex between them.
If this vertex mediates a path of length two and the original arrow
is absent, measuring it removes the projected arrow. Conditional on the
positions, this occurs with probability $p^2(1-p)$. This proves the
lower bound. For the upper bound use $\Prob(D_*)\leq L\Prob(D_t)$
and \cref{cor:finite-invariance} with $n=2$ and $r=1$.
\end{proof}

Let $E_{\rm arr}$ be the event that the initial projection contains an arrow
in either direction. Since $D_t\subseteq E_{\rm arr}$,
\[
  \Prob(D_t\mid E_{\rm arr})=\frac{\Prob(D_t)}{\Prob(E_{\rm arr})}.
\]
The same identity holds for $D_*$. By \cref{cor:finite-latent},
$\Prob(E_{\rm arr})\to1$, so both rates persist given $E_{\rm arr}$.

Suppose the agent is given only the initial projection $\mathcal P_0=\proj{V}(G_\Lambda)$.
She may choose a latent vertex $J$ using $\mathcal P_0$ and independent randomness.
Permuting the latent vertices leaves $\mathcal P_0$ unchanged and permutes the
events $D_t$. Thus, for each fixed $t$,
\[
 \Prob(D_J\mid \mathcal P_0)
 =\sum_{s\in\Lambda}\Prob(J=s\mid \mathcal P_0)\Prob(D_s\mid \mathcal P_0)
 =\Prob(D_t\mid \mathcal P_0).
\]
In particular, such a rule has success probability of order $1/L^2$.
This rate averages over the initial projection.

An agent who also knows the label order can attain order $1/L$.
She measures the unique intervening vertex whenever there is one
and chooses arbitrarily otherwise. The lower bound in the proof
applies to her rule, and $\Prob(D_*)$ bounds the success probability
of any rule choosing one variable. The order is latent under $\Wp$.
A rule using sample data would require a model for those data.

\subsection{Information about a mediator}\label{sec:mediator}

We continue with $V=\{i,j\}$ and $0<p<1$.
Let $M_t$ be the event that a prespecified $t$ lies on at least one
directed path between $i$ and $j$, and let $H_t$ be the event that
there is such a path of length two through $t$. We use the word
\emph{mediator} here in the graphical sense. The agent may know that
one path goes through tar and still be uncertain whether they all do.
These events satisfy $D_t\subseteq M_t$ and $H_t\subseteq M_t$.
A direct arrow may coexist with the two-edge path in $H_t$.
All probabilities below condition on graph events under $\Wp$.

\begin{proposition}[A known mediator]\label{prop:known-mediator}
For a fixed $t\in\Lambda$ and fixed $0<p<1$, both
$\Prob(D_t\mid M_t)$ and $\Prob(D_t\mid H_t)$ are of order $1/L^2$.
In fact,
\[
 \Prob(D_t\mid M_t)=\frac{\Prob(D_t)}{\Prob(M_t)}
 \quad\text{and}\quad
 \Prob(M_t)\longrightarrow \frac13.
\]
Let $h_m$ be the probability that the first vertex fails to reach the
last in an ordered random DAG with $m$ intermediate vertices and
independent forward edges of probability $p$. Then
\begin{equation}\label{eq:known-mediator}
 \Prob(D_t\mid H_t)
 =\sum_{m=0}^{L-1}\frac{(m+1)(L-m)}{\binom{L+2}{3}}\,h_m .
\end{equation}
\end{proposition}

\begin{proof}
Since $D_t\subseteq M_t$, the first identity follows. For $M_t$ to
occur, $t$ must be between $i$ and $j$ in label order, an event of
probability $1/3$. By exchangeability we may let $\Lambda$ increase
to $\N\setminus V$ with $t$ in every set. Almost surely the three
vertices become pairwise comparable by \cref{cor:saturation,lem:finite-witness}
applied to $\{i,j,t\}$. On that event the middle vertex lies on a
path between the other two. Thus $\Prob(M_t)\to 1/3$, and the claim
for $M_t$ follows from \cref{cor:finite-invariance}.

Given $H_t$, the three positions occupied by $i,j,t$ are uniform
among the $\binom{L+2}{3}$ triples, with $t$ in the middle. Indeed,
the required two edges have probability $p^2$ for every such placement.
If $m$ other vertices lie between the endpoints there are $L-m$
choices for the earlier position and $m+1$ for the position of $t$.
Measuring $t$ removes the arrow precisely when no path remains after
deleting $t$. The other edges retain their original law, so the
conditional probability of this event is $h_m$. This proves
\eqref{eq:known-mediator}.

The term $m=0$ alone gives a lower bound of
$6(1-p)/((L+1)(L+2))$, since $h_0=1-p$. For the upper bound use
$\Prob(D_t\mid H_t)\leq\Prob(D_t)/\Prob(H_t)$ and
$\Prob(H_t)=p^2/3$.
\end{proof}

In the opening example the agent also knows that $X\dedge Y$ is
absent from the underlying DAG. Take $V=\{X,Y\}$ and include $T$
among the $L$ latent vertices. Given $H_T$, the two orientations of
the path have the same probability of arrow loss by symmetry.
Fix the orientation $X\dedge T\dedge Y$. The edge $X\dedge Y$ is
still an independent Bernoulli trial with probability $p$. Its
absence is necessary for $D_T$ and completes the specification of
$C$. Thus
\[
 \Prob(D_T\mid C)=\frac{\Prob(D_T\mid H_T)}{1-p}.
\]
By \cref{prop:known-mediator}, this probability is of order $1/L^2$
for fixed $0<p<1$. This probability is also an upper bound,
given $C$, on the probability that $\{T\}$ satisfies all three
conditions of the front-door criterion. With $T$ as the only
latent vertex the probability of arrow loss given $C$ is one. In the infinite graph the probability that every directed path
from $X$ to $Y$ passes through $T$, given $C$, is zero by \eqref{eq:chain-intro}.

For $p=1/2$ and $L=100$, the recursion in \cref{app:computations}
gives the following probabilities, rounded to six decimal places.
\begin{center}
\begin{tabular}{@{}lr@{}}
\toprule
Information about the graph & Probability of arrow loss\\
\midrule
None beyond the prior & $\Prob(D_T)=0.000300$\\
An arrow is present & $\Prob(D_T\mid E_{\rm arr})=0.000310$\\
Tar lies on a directed path between $X$ and $Y$ & $\Prob(D_T\mid M_T)=0.000990$\\
A directed path of length two goes through $T$ & $\Prob(D_T\mid H_T)=0.002592$\\
The restriction is exactly $X\dedge T\dedge Y$ & $\Prob(D_T\mid C)=0.005184$\\
\bottomrule
\end{tabular}
\end{center}
The fourth row allows either direction. Specifying the direction
$X\dedge T\dedge Y$ leaves the probability unchanged by symmetry.
Learning also that $X\dedge Y$ is absent gives the last row.

\section{Causal effects and Bayesian learning}\label{sec:finite}

We have seen that by specifying a prior over graphs the
agent may have assigned probability one to certain claims
about the causal structure of her environment. We are
now interested in finding out what the agent can infer
from such claims regarding the consequences of performing
an action.

Let us go back to the example of smoking. Upon learning
that the restriction to $X,T,Y$ consists precisely of
the chain $X\dedge T\dedge Y$, the agent assigns
probability one to the existence of another directed
path from smoking to lung cancer avoiding tar deposits.
What probability should she now assign to the event that
an intervention on smoking changes the distribution of
lung cancer?

In order to answer this question we must also consider
the mechanisms by means of which the values of the
variables are obtained. As discussed in
\cref{sec:prelim-infinite}, we will consider interventions
only in finite systems.

\subsection{Causal Bayesian networks}\label{sec:prelim-graphs}

A \emph{causal Bayesian network} over a finite set $\bar V$ is a pair $(G,\theta)$,
where $G\in\DAGs{\bar V}$, each $X_v$ takes values in a measurable space
$\mathcal{X}_v$, and $\theta=(p_v)_{v\in\bar V}$ is a family of \emph{mechanisms},
that is, conditional distributions $p_v(dx_v\mid x_{\pa_G(v)})$. Drawing
from these distributions in a topological order gives the observational
law. On finite state spaces its mass function is
$P(x_{\bar V})=\prod_{v\in\bar V}p_v(x_v\mid x_{\pa_G(v)})$.
An intervention $\doop(X_A=x_A)$ replaces the mechanisms of the variables in
$A$ by point masses at $x_A$ \citep[Sec.~1.3]{pearl2009causality}. For $i\ne j$ in a measured set $V\subseteq\bar V$,
write $X=X_i$, $Y=X_j$ and $Z=X_{V\setminus\{i,j\}}$. We distinguish
four questions about a finite system on $\bar V$.

\begin{enumerate}[label=(\roman*),leftmargin=*]
\item \emph{Ancestry.} Is there a directed path from $i$ to $j$ in $G$?
The answer depends only on the graph.
\item \emph{Direct causation relative to $V$.} For some fixed $z$, does
\[
  P_\theta(Y\in\cdot\mid \doop(X=x,Z=z))
\]
differ for two values of $x$? We use this distributional criterion
throughout \citep[cf.][]{woodward2003making}. Variables outside $V$
retain their mechanisms.
\item \emph{Nonzero total effect.} Does the response
$Q_\theta(x)=P_\theta(Y\in\cdot\mid\doop(X=x))$ vary with $x$?
Here $Z$ also retains its mechanisms.
\item \emph{Identification.} Within a specified class of networks, do
any two networks with the same observational law of $X_V$ have the
same $Q_\theta(x)$ for every $x$? If so, we call the response
\emph{identified}. This question concerns the entire class, even when
the actual response happens to be constant.
\end{enumerate}

For identification on a given DAG we fix the finite state space of
each measured variable in advance, with at least two values each.
Latent variables may have arbitrary measurable state spaces. A parent
is an allowed input to a mechanism, which may ignore that input. We
impose neither causal minimality nor faithfulness. A law on finite
state spaces is strictly positive if every joint outcome has positive
probability.

\subsection{Direct causation relative to a set of variables}\label{sec:two-ways}
The same variable can be a direct cause of another relative to
one set of variables and cease to be a direct cause relative to
a larger set \citep{woodward2003making,woodward2016problem}.
We can relate this observation to the definition of latent
projection as follows.

Under $\doop(X=x,Z=z)$ we remove the arrows entering $i$ and
those entering the vertices corresponding to $Z$. Only the latter
can interrupt a directed path from $i$ to $j$. Unless a
path from $i$ to $j$ survives, changing $x_i$ cannot change the law of
$X_j$, by recursion in topological order. The surviving paths are
exactly those giving a projected arrow. Hence relative direct causation
requires that arrow. The converse fails if a mechanism ignores a
parent or the contributions of different paths cancel
\citep[cf.][Prop.~5.11]{bongers2021foundations}.

Consider the three-variable system $X\dedge T\dedge Y$ from
the introduction. Suppose $T=X$ and $Y=T$ for binary variables.
Smoking is a direct cause of cancer relative to $\{X,Y\}$ by our
criterion. Relative to $\{X,T,Y\}$, fixing $T$ by intervention
makes the law of $Y$ independent of the choice of $X$. The total
response remains the point mass at $x$ under $\doop(X=x)$ in
both descriptions. Interventions on $X,Y$ alone cannot in general
distinguish this chain from a single edge with $Y=X$.

Conversely, take independent fair bits $X,Z$ and let $Y$ be their
sum modulo two. Fixing $Z$ makes $Y$ change with $X$, so $X$ is a
direct cause relative to $\{X,Z,Y\}$. Under $\doop(X=x)$ alone, $Y$
is fair for both values of $x$. The total effect in our distributional
sense is zero.

\subsection{Identification given the causal structure}\label{sec:finite-identification}
Consider now an agent who knows the whole DAG, including which
variables are unmeasured, as well as the joint distribution of
the variables that she measures. We will be interested in whether
this information suffices to determine $Q_\theta(x)$.

The lack of identification for a graph consisting of the two
edges $X\dedge Y$ and $X\bedge Y$ is a well-known result
\citep[Theorem~2]{shpitser2006identification}. For a discussion
of the role of positivity of the observational distribution see
\citet{kivva2022revisiting}. In our case the DAG is obtained by
restricting the random graph drawn by the agent. We will show
how to construct two causal Bayesian networks on this same DAG
and then consider the case in which the agent is given a particular
strictly positive distribution for the measured variables.

The following observation uses the fact that a mechanism may
ignore some of its inputs.

\begin{lemma}[Larger systems]\label{lem:monotone}
Let $G$ be a DAG on $\N$, let $V\subseteq S\subseteq S'$ be finite subsets of
$\N$, and let $i,j\in V$. If the effect of $X_i$ on $X_j$ is not identified
from the distribution of $X_V$ in the class of causal Bayesian networks with
graph $\induced{G}{S}$, then it is not identified in the class of causal
Bayesian networks with graph $\induced{G}{S'}$.
\end{lemma}

\begin{proof}
Let $(\induced{G}{S},\theta)$ be a network in the first class. Give every
variable in $S'\setminus S$ a fixed law which ignores its parents, for instance
a point mass, and let every variable in $S$ keep its mechanism as a function of
its parents in $S$, ignoring its parents in $S'\setminus S$. Since
$\induced{G}{S}$ is an induced subgraph of $\induced{G}{S'}$, this is a
network with graph $\induced{G}{S'}$. It gives $X_S$ the same law as
$(\induced{G}{S},\theta)$, before and after any intervention on variables in
$S$, since no mechanism of a variable in $S$ depends on the added variables.
Two networks which witness that the effect is not identified with graph
$\induced{G}{S}$ thus give two networks which witness the same with graph
$\induced{G}{S'}$.
\end{proof}

With the measured set and this mechanism class fixed, nonidentification
persists when latent vertices are added. This
is why \cref{cor:commitments} is stated for every finite set of latent
variables which contains a given one.

\begin{corollary}[Forward and reverse responses]\label{cor:commitments}
Let $G$ be generated by $\Wp$ with $0<p\leq1$ and fix a finite
measured set $V$ with at least two vertices. Almost surely there is
a finite $\Lambda_0\subset\N\setminus V$ such that for every finite
$\Lambda_0\subseteq\Lambda\subset\N\setminus V$ and each $i,j\in V$
with $U_i<U_j$, the following holds on $\induced{G}{V\cup\Lambda}$.
There exist two networks on this same DAG
which agree on a strictly positive law of $X_V$. In one the distribution of $X_j$ under $\doop(X_i=x)$ is
constant in $x$, and in the other it varies with $x$. Thus the
forward response is not identified. The reverse response is
identified and equals the observational marginal of $X_i$ for every
intervention value of $X_j$.
\end{corollary}

\begin{proof}
Conditional on the labels in $V$, each vertex outside $V$ is a
parent of all of $V$ with probability $p^{|V|}\min_{v\in V} U_v>0$
almost surely. For a given ordered pair it lies on a path of length
two between them with probability $p^2(U_j-U_i)>0$. The trials for
different candidates are independent. Almost surely we can choose
a single parent common to all of $V$ and an intermediate vertex
for each pair in the direction of the labels.
These finitely many vertices form $\Lambda_0$.

Fix the pair and write $X=X_i$, $Y=X_j$. Let $H$ be the common parent
and $M$ the chosen intermediate vertex on $X\dedge M\dedge Y$.
The arrows we use are $H\dedge X$, $H\dedge Y$, $X\dedge M$ and
$M\dedge Y$. All other inputs may be ignored. Give all remaining
vertices independent, strictly positive laws, choosing binary states
for the remaining latent vertices.

Let $H$ be a fair bit and draw $X$ from a strictly positive channel
$K(x\mid h)$ with distinct rows. Put
\[
 r_x=\Prob(H=1\mid X=x)=\frac{K(x\mid 1)}{K(x\mid 0)+K(x\mid 1)}
\]
and use $M\mid X=x\sim\mathrm{Bernoulli}(r_x)$ in both networks.
Choose a second strictly positive channel with two distinct rows
$R_0,R_1$ on the state space of $Y$. The first network draws $Y$
from $R_H$, the second from $R_M$. Since $(X,H)\eqd(X,M)$, both
give the same law of $(X,Y)$ and hence of $X_V$. The full joint laws
are strictly positive as well.

Under $\doop(X=x)$, $H$ remains fair and the mechanism of $M$ still
uses $r_x$. The two responses are therefore
\[
 Q_0(x)=\tfrac12 R_0+\tfrac12 R_1,\qquad
 Q_1(x)=(1-r_x)R_0+r_xR_1.
\]
The $r_x$ cannot all coincide, since then $H$ and $X$ would be
independent despite the distinct rows of $K$. Thus $Q_1$ varies
with $x$. In the reverse direction $j$ cannot be an ancestor of $i$,
so intervening on $X_j$ leaves the marginal law of $X_i$ unchanged.
\end{proof}

\subsection{An example with binary variables}\label{sec:binary}
In order to illustrate the previous result let us consider the
case in which $X$ and $Y$ take values in $\{0,1\}$.

Let $K$ copy its input with probability $9/10$ and let the second
channel copy its input with probability $3/4$, flipping the bit
otherwise. In both networks $X$ is fair and
$\Prob(Y=x\mid X=x)=7/10$ for both $x$. By intervening on $X$ in each of the
two networks we obtain the following probabilities.
\begin{center}
\begin{tabular}{@{}lccc@{}}
\toprule
Input to the channel for $Y$ &
$\Prob(Y=1\mid \doop(X=0))$ &
$\Prob(Y=1\mid \doop(X=1))$ & Difference\\
\midrule
$H$ & $0.5$ & $0.5$ & $0$\\
$M$ & $0.3$ & $0.7$ & $0.4$\\
\bottomrule
\end{tabular}
\end{center}
The projection onto $\{X,Y\}$ is the bow graph of
\citet[Thm.~2]{shpitser2006identification}. The parent $H$ and
intermediate vertex $M$ used here belong to the sampled finite DAG.

We can also obtain an effect of the opposite sign. Let $L_H,L_M$ be the two conditional tables for $Y$ given
its parents in the example. Keep every other mechanism fixed and
use $L_\tau=L_H+\tau(L_M-L_H)$. At $\tau=-1/4$ each entry is
between $1/8$ and $7/8$, and each row still sums to one.
Only one factor in the joint law varies, so the measured and
interventional laws are affine in $\tau$. The measured law agrees
at $\tau=0$ and $\tau=1$ and is therefore constant. The risk
difference is $0.4\tau$. In particular, at $\tau=-1/4$ the two
intervention probabilities in the table become $0.55$ and $0.45$.
The agent can thus obtain risk differences $-0.1$, $0$ and $0.4$
from the same DAG and the same measured law.

Keeping all other mechanisms fixed, suppose that the agent
considers only two mechanisms for $Y$, namely $L_H$ and
$L_M$, to which she assigns probabilities $1-w$ and $w$,
respectively. For any i.i.d.\ observational sample of the
measured variables both likelihoods are equal and strictly
positive. Therefore, the posterior probability of a nonzero
effect is $w$ and the posterior mean risk difference is
$0.4w$.

Recall that for $\tau=-1/4$ we obtained the same
observational distribution and a risk difference of
$-0.1$. By considering only $L_H$ and $L_M$, the agent
has assigned probability zero to a negative effect.

It is interesting to notice that the agent may have
arrived at such a conclusion simply by considering two
particular mechanisms for $Y$, without ever having asked
herself what probability she wished to assign to a
negative effect. A similar situation was encountered
in \cref{sec:enlargement} when specifying a prior over
graphs.

\subsection{Identification for a given observational distribution}

Suppose that $X$ and $Y$ are binary and write
$p_{xy}=\Prob(X=x,Y=y)$ and $q_x=\Prob(Y=1\mid\doop(X=x))$.
In the factorization of the full observational law the mechanism
of $X$ contributes a factor between zero and one. Removing this
factor, keeping $X=x$ in the remaining mechanisms and integrating
over all variables other than $X,Y$ with $Y=y$ gives $\Prob(Y=y\mid\doop(X=x))$.
Thus $p_{x1}\le q_x$ and $p_{x0}\le 1-q_x$, so
\[
 p_{x1}\le q_x\le 1-p_{x0}=p_{x1}+\Prob(X\ne x).
\]
Combining the lower bound for $q_1$ with the upper bound for $q_0$,
and conversely, gives
the classical bounds of \citet{robins1989analysis} and
\citet{manski1990bounds} (see also \citealt[eqs.~(2) and (3)]{richardson2014bounds}),
\[
 -p_{01}-p_{10}\le q_1-q_0\le p_{00}+p_{11}.
\]
In the example $p_{00}=p_{11}=0.35$ and $p_{01}=p_{10}=0.15$,
giving $[-0.3,0.7]$. More generally, if
all four cells are positive, the interval contains values of both
signs. These bounds alone do not tell us
which values can be realized by positive local mechanisms on the
particular finite DAG while preserving the law of all the other
measured variables jointly with $(X,Y)$.

Under $\Wp$ the finite witnesses of \cref{cor:commitments} exist
almost surely. Fix a finite induced DAG containing them and $V$,
and a pair in the direction of the order. For \emph{every} strictly
positive law $P$ on $X_V$, the construction in
\hyperref[par:prescribed]{\emph{A prescribed observational law}}
in \cref{app:proofs} realizes $P$ and permits the same variation
of the mechanism of $Y$ alone. For binary $X,Y$ the construction uses
the example with weight $\alpha>0$ and a second component whose
response is constant in $X$. The resulting risk difference is
$0.4\alpha\tau$ for all $\tau$ sufficiently close to zero. Thus an open interval about zero is attainable.
The width of this interval may depend on $P$. Finding sharp bounds
for the risk difference would require a separate
argument. We have allowed each mechanism to ignore some of its
parents. The argument therefore gives no such guarantee under
minimality or faithfulness.

\citet{zhang2022partial} give finite representations for discrete
counterfactual bounding problems and \citet{duarte2024automated}
develop optimization methods for bounding causal quantities. Our
question is which structures capable of supporting this ambiguity
the agent obtains almost surely from her graph prior. To put
probabilities on the different signs she needs a prior on mechanisms.

Restrictions on those mechanisms or on latent capacity can matter.
\citet{gordon2023limited} study recovery of finite mixtures with a
global hidden parent under conditions on the graph and mixture
components. Our construction for arbitrary $P$ allows a sufficiently
large latent state space. It can also use binary latent variables
on a possibly larger finite witness set (\cref{app:proofs}).
Bounding the number of states per vertex still permits many joint
states. \citet{li2026identifiability} study identification from the
treatment and outcome alone under linearity and assumptions on the
noise distributions. Here the measured state spaces are finite and
we allow unrestricted stochastic mechanisms.

\subsection{Learning in the presence of unmeasured variables}
\citet{ghosh2026failure} study the conditions under which a score
favors a spurious edge between two variables with a latent confounder
in a linear Gaussian network. In our case we are interested in
what the agent can infer from knowing that the latent projection
is saturated under the order prior. All pairs are adjacent, so
separation gives no conditional independence involving the measured
variables. Under $\Wp$ we can say more. Almost surely there is a latent
parent common to all the measured vertices. In a finite system
we will require that this parent be included. The distinction between
pairwise edges and a parent shared by several variables is also
important in the representation by mDAGs of \citet{evans2016graphs}.

\begin{remark}\label{rem:no-constraints}
Under $\Wp$, almost surely, for every finite $V$ there is a latent vertex with
an edge into every vertex of $V$. Hence, for every finite
$\Lambda\subset\N\setminus V$ which contains such a vertex, every distribution of
$X_V$ is the marginal of a causal Bayesian network with graph
$\induced{G}{V\cup\Lambda}$ (\cref{app:proofs}). This stronger conclusion
uses one common parent of all the measured vertices, with a sufficiently
large state space. Pairwise adjacency alone gives the graphical conclusion
about conditional independences in \cref{sec:prelim-projection}.
\end{remark}

Thus, allowing the mechanisms to vary, we can obtain the same
observational laws for different orders of the measured variables.
The prior on mechanisms determines how much weight each order
gives to these laws. The resulting marginal likelihoods can differ,
so the data may change the agent's probabilities for the orders
\citep{kadane1974role,poirier1998revising,gustafson2015bayesian}.
The conclusion $\Pi_d(B)=0$ in \cref{sec:enlargement} requires only
absolute continuity of the posterior with respect to the prior.

\section{Coherence of the prior distributions}\label{sec:coherence}

So far we have assumed that the agent assigns a
probability distribution over DAGs on a countably
infinite collection of potential variables. From this
distribution we have obtained a probability distribution
over graphs for each finite set of measured variables.

An agent who is unwilling to make some of the judgments
described in the previous sections may ask why she should
specify a prior over an infinite collection of variables
in the first place. She could instead assign a probability
distribution over graphs for each finite set of variables
she decides to measure.

If she proceeds in this way, it would seem reasonable to
require that the distributions she assigns to the different
sets of variables be consistent with one another. To what
extent does this requirement itself restrict the beliefs
that the agent can express by means of these distributions?

We will say that a family of distributions is coherent
with respect to a given operation if, whenever $V\subset V'$,
applying the operation to a graph drawn according to the
distribution on $V'$ gives a graph having the distribution
which the agent assigned to graphs on $V$. We will consider
two such operations, namely restriction and latent projection.

\subsection{Coherence under restriction}\label{sec:uniform}
An example of a family which is coherent under restriction is
given by the order prior (\cref{lem:order-prior}). Consider the
case of the uniform distribution over DAGs.

\begin{proposition}\label{prop:uniform-not-projective}
The restriction of $\PU_4$ to $[3]$ differs from $\PU_3$. Consequently,
no random DAG on $\N$ can have both $\PU_3$ and $\PU_4$ as its
restriction laws.
\end{proposition}

\begin{proof}
There are $543$ labeled DAGs on four vertices and $25$ on three
(\cref{tab:ancestry}). For the restriction of $\PU_4$ to be uniform,
each DAG on $[3]$ would have to occur as the restriction of exactly
$543/25$ DAGs on $[4]$. Since $25$ does not divide $543$, this is impossible. The last claim follows
because restricting first to $[4]$ and then to $[3]$ gives the same
graph as restricting directly to $[3]$.
\end{proof}

\citet{claassen2012bayesian} made a similar observation for the probability of a
marginal independence, and proposed to obtain priors over structures of
different sizes by marginalizing a single prior over a larger set of variables.

In \cref{prop:uniform-not-projective} the discrepancy already
occurs when we obtain the smaller graph simply by deleting a
vertex. We may also ask under what conditions the restriction
gives the same directed edges as the latent projection.

\begin{example}[Tar deposits]\label{ex:tar}
Let $V=\{X,Y\}$ and $V'=\{X,T,Y\}$. First restrict $G$ to $V'$.
The only possible contribution to an arrow $X\dedge Y$ from
projecting out $T$, beyond an original edge, comes from the
chain event $C$ of \eqref{eq:chain-intro}. Thus
\[
 \Pi\{X\dedge Y\in\projdir{V}(\induced{G}{V'})\}
 = \Pi\{X\dedge Y\in\induced{G}{V}\}+\Pi(C).
\]
Under full support the gap is strictly positive. This comparison
uses only three vertices. In \eqref{eq:chain-intro} we
project the entire infinite graph, where another path almost
surely avoids $T$ given $C$.
\end{example}

\subsection{Directed coherence}\label{sec:restriction}

\begin{definition}[Directed coherence]\label{def:directed-coherence}
A random DAG $G$ on $\N$ is \emph{directed-coherent} if, for all finite
$V\subset\bar V\subset\N$, $\induced{G}{V}=\projdir{V}(\induced{G}{\bar V})$
almost surely.
\end{definition}

\begin{proposition}\label{prop:induced-poset}
A random DAG $G$ on $\N$ is directed-coherent if and only if it is almost surely
transitively closed. If, in addition, $G$ is exchangeable, then its edge relation
is an exchangeable random strict partial order, and its law is a mixture of the
laws of $G_W$ over order-compatible kernels $W$ such that $W(x,z)=1$
for almost every $(x,z)$ with $W^{(2)}(x,z)>0$
\citep{janson2011poset,hladky2015poset}.
\end{proposition}

By \cref{cor:ancestral-order}, the directed part of the projection
of the infinite exchangeable graph is already transitively closed.
Here we ask for the arrows of the \emph{restriction itself} to
record ancestry, even when we project from a larger finite system.
In \cref{ex:tar} directed coherence would force $\Pi(C)=0$,
since $X\dedge T$ and $T\dedge Y$ would entail $X\dedge Y$ in
the restriction itself. Directed coherence is therefore incompatible with
full support under restriction. Without directed coherence, an edge in the
restriction records parenthood in the specified DAG. Either
interpretation still requires mechanisms
for a claim about a nonzero effect. For $n\ge3$,
each $\PU_n$ and each $\PO_n$ gives positive probability to DAGs which are not
transitively closed. Under $\PO_n$ the probability that two fixed
variables are comparable changes with $n$. It is $0.62$ for
$n=5$ and $0.97$ for $n=100$ (\cref{tab:comparability}).

For an exchangeable prior we can read the condition on $W$ directly.
Given the kernel and the labels $x,z$ of two vertices, $W^{(2)}(x,z)$
is the probability that a given third vertex mediates a path of length
two between them. Given the kernel, for almost every pair of labels with
$W^{(2)}(x,z)>0$, a directed-coherent prior assigns probability one to the
direct edge between the two vertices.
Under the canonical prior with $0<p<1$, a third
vertex can mediate whenever $x<z$, yet the direct edge has probability
$p$. By \cref{thm:invariance}, the directed projection records ancestry.
Hence, by \cref{prop:induced-poset}, an exchangeable $G$ is directed-coherent
precisely when, almost surely, $\induced{G}{V}=\projdir{V}(G)$ for every
finite $V$. Indeed, if $G$ is transitively closed, then $\induced{G}{V}$ is
the ancestor relation of $G$ on $V$, which is $\projdir{V}(G)$. Conversely,
on $V=\{i,j\}$ the equality requires an edge from $i$ to $j$ whenever $i$ is
an ancestor of $j$, so $G$ is transitively closed.

\subsection{Coherence under latent projection}\label{sec:sufficiency}
In Bayesian structure learning we often assume that the causal
structure among the variables considered by the agent is a DAG.
Suppose we wish to retain this assumption for every finite
selection of variables and also require coherence under latent
projection.

\begin{definition}[Coherent family]\label{def:coherent-family}
For every finite $V\subset\N$, let $\Pi_V$ be a law on $\DAGs{V}$. The family
$(\Pi_V)$ is \emph{coherent under latent projection} if, for all finite
$V\subset V'$ and $G'\sim\Pi_{V'}$, the graph $\proj{V}(G')$ has law $\Pi_V$.
\end{definition}

Since $\Pi_V$ is a law on DAGs, the definition requires $\proj{V}(G')$ to have no
bidirected edges almost surely.

\begin{proposition}\label{prop:one-child}
If $(\Pi_V)$ is coherent under latent projection, then, for every finite $V$,
$\Pi_V$-almost surely every vertex has at most one child. Conversely, if every
vertex of a DAG $g$ has at most one child, then $\proj{V}(g)$ has no bidirected
edges, and every vertex of $\proj{V}(g)$ has at most one child.
\end{proposition}

To prove the first part, let $G'\sim\Pi_{V'}$. If $k$ has two children
$i$ and $j$ in $G'$, then $\proj{V'\setminus\{k\}}(G')$ contains $i\bedge j$.
By coherence this last event has probability zero, since
$\Pi_{V'\setminus\{k\}}$ is a law on DAGs.
Thus a coherent family rules out, for instance, a DAG in which smoking
is a parent of both cancer and heart disease. A vertex can still have
many descendants. The converse in \cref{prop:one-child} concerns closure
of a class of graphs under projection. Laws supported on that class
must still agree under projection to form a coherent family. Neither
assertion uses exchangeability.

Suppose now that the agent obtains all these graphs by projecting
a single exchangeable DAG over the potential variables. There is
then a further restriction.

\begin{corollary}[Projections without bidirected edges]\label{cor:empty}
Let $G$ be an exchangeable random DAG on $\N$. Almost surely, either
$G$ is empty or some two-vertex projection contains a bidirected
edge. In particular, if every finite projection is almost surely
a DAG, then $G$ is almost surely empty.
\end{corollary}

\begin{proof}
On the probability-one event in \cref{lem:degrees}, if $G$ contains
an arrow, its tail $k$ has infinitely many children. For two such
children $i,j$, the vertex $k$ is latent in the projection onto
$\{i,j\}$ and supplies $i\bedge j$.
\end{proof}

In fact, absence of bidirected edges in the projection onto one
fixed pair with probability one suffices, by exchangeability and
countability. The next example shows why we distinguished a family
of finite laws from a prior on a single infinite DAG.

\begin{example}[Random path]\label{ex:path}
For every finite $V$, let $\Pi_V$ be the law of the DAG obtained by ordering $V$
uniformly at random, $v_1,\dots,v_n$, and adding the edges $v_k\dedge v_{k+1}$.
Projecting out a vertex joins its predecessor with its successor, and the order
induced on a subset of $V$ is again uniform, so the family is coherent under
latent projection. It is also invariant under relabeling. We show
in \cref{app:proofs} that there is no random DAG $G$ on $\N$ such that $\proj{V}(G)\sim\Pi_V$ for every finite $V$.
\end{example}

\subsection{Other families of random graphs}
In \cref{ex:path} we can retain symmetry and coherence for the
finite laws by giving up the requirement of a single underlying
DAG on $\N$. Alternatively, \cref{prop:declared-types,ex:unique-mediator}
illustrate how one can change the symmetry imposed on the prior. A different possibility would be to start with a
sparse random graph model. Recall that, conditionally on $\alpha$,
the exchangeable graphs of \cref{sec:kernels} are almost surely
empty or dense. Sparse models, such as those considered by
\citet{caron2017sparse,veitch2015class}, use a different notion of
exchangeability. This leaves us with the following question.

\begin{question}\label{q:characterize}
Among families of laws on acyclic directed mixed graphs that
are invariant under relabeling and coherent under latent projection,
which allow a projected arrow to disappear with positive probability
when one more variable is measured? For a sparse random DAG, how
does the law of its latent projection depend on the model and on
the rule used to select the measured vertices?
\end{question}

\section{Conclusions}\label{sec:discussion}
In Bayesian nonparametric inference an agent may find
it difficult to specify a prior which represents her
beliefs about each of the objects under consideration.
She may then choose a prior by requiring that it satisfy
certain properties, such as symmetry and full support.
In this work we have studied some of the consequences
of making such a choice when the agent is uncertain
about the causal structure of her environment.

We have shown that exchangeability over a countably
infinite collection of potential variables imposes
substantive restrictions on the causal claims to which
the agent can assign positive probability, even when
every finite DAG has positive probability under
restriction. In particular, the agent assigns probability
one to the event that enlarging any finite set of measured
variables by a finite number of additional variables
leaves unchanged the directed and bidirected edges of
the latent projection among the originally measured
variables.

Let us go back to the example given in the introduction. Suppose
that the agent assigns positive probability to every finite DAG
under restriction. In particular, she assigns positive probability
to the event $C$ that the restriction to smoking, tar deposits
and lung cancer consists precisely of $X\dedge T\dedge Y$.
Suppose now that we tell her that $C$ has occurred. By
\cref{thm:invariance} she assigns probability one to the existence
of another directed path going from smoking to lung cancer and
avoiding tar deposits. An interesting aspect of this result is
that the agent can reach such a degree of certainty without
having specified any particular variable through which this
other path would go.

One may ask whether we could have arrived at the same conclusion
by considering a sufficiently large finite number of variables.
In order to see the importance of the assumption of an infinite
collection, consider again the events $B$ and $C$ defined in
\cref{sec:prelim-exchangeability}.

Let $(V_m)_{m\geq1}$ be an increasing sequence of finite sets
containing $X,T,Y$ whose union is $\N$. Let $B_m$ be the event
that $X$ is an ancestor of $Y$ in $\induced{G}{V_m}$ and that
every directed path from $X$ to $Y$ in this restriction passes
through $T$. Under the assumptions of the smoking example,
\[
 \Pi(B_m\mid C)>0\quad\text{for every }m,
 \qquad
 \lim_{m\to\infty}\Pi(B_m\mid C)=\Pi(B\mid C)=0.
\]
For each $m$ the restriction can consist of the chain and
isolated vertices. On $C$ the path through $T$ is always
present, so that $B_m\cap C$ decreases to $B\cap C$. Indeed,
any directed path avoiding $T$ has finitely many vertices
and will eventually appear in a restriction. Continuity from
above gives the limit. Notice that we are increasing the number
of potential variables considered while keeping fixed the
information available to the agent.

Recall the example of the Dirichlet process given in the
introduction. With a base measure of full support on the real
line, every weak neighborhood of the standard normal distribution
has positive probability, even though a draw from the process
is almost surely discrete. In our case, given $C$, the agent
assigns positive probability to each $B_m$ and zero probability
to their intersection. In specifying a prior with full support
under restriction she may never have asked herself what
probability she wished to assign to this intersection.

The agent may arrive at an exchangeable prior by making a
rather simple choice for each finite number of variables.
Consider again the order prior $\PO_n$ of
\cref{lem:order-prior}. Suppose that for every $n$ the agent
chooses an ordering uniformly at random and includes each
forward edge independently with probability $1/2$. If she
uses these distributions as the laws of the restrictions of
a single DAG, she has already determined the distribution of
the infinite graph and, consequently, that of each of its
finite latent projections. For instance, for two given
variables she assigns probability $1/2$ to the empty
restriction and probability one to the presence of both
a directed and a bidirected edge in the latent projection.
The agent may have chosen this procedure simply because she
had no reason to prefer one ordering of the variables over
another or one compatible parent set over another.

For the more general case in which each forward edge is
included independently with probability $0<p<1$, we have
also obtained bounds for finite systems. Suppose that the
agent has measured two variables and that there are $L$
unmeasured variables. The probability that measuring a
prespecified one of them removes the projected arrow is of
order $1/L^2$, whereas the probability that there exists
at least one whose measurement would remove the arrow is
of order $1/L$. An agent who knows only the initial projection
cannot improve upon the first rate by choosing which variable
to measure. An agent who also knows the ordering can attain
the second rate (\cref{sec:measurement-choice}).

In the example of smoking, even if the agent is given the
additional information $C$, the probability that measuring
tar deposits removes the projected arrow is still of order
$1/L^2$ (\cref{sec:mediator}). Thus we also obtain, for this
particular prior, the rate at which $\Pi(B_m\mid C)$ goes to
zero, taking $L=|V_m|-2$.

The two priors considered in \cref{sec:escape} illustrate
another consequence of specifying a prior by considering
its support. Both assign positive probability to every
finite DAG under restriction. Nevertheless, the probabilities
of a common ancestor for two given variables are $1$ and
$1/2$, respectively. Their finite restriction laws differ.
For instance, the probability of adjacency in the restriction
to two vertices is $p$ under $\Wp$ and $p/2$ in
\cref{ex:halves}, using the same $0<p<1$. Two agents who
agree on all the finite restriction laws also agree on the
law of the infinite DAG and hence on every projection law.

There is, however, a judgment on which both agents
agree. Both assign probability zero to $B$. Suppose now
that one of the agents obtains information which allows
her to distinguish smoking, tar deposits and lung cancer
from the other variables. Her posterior distribution
may no longer be exchangeable. Nevertheless, as long
as it is absolutely continuous with respect to her prior,
she will continue to assign probability zero to $B$.

Regarding the consequences of an action, we have seen that
an agent who knows the causal graph of a finite system and
the joint distribution of the measured variables may still
be unable to determine whether performing the action will
have any effect. In particular, for the finite DAGs of
\cref{cor:commitments}, we have shown in
\cref{app:proofs} that given any strictly positive joint
distribution of the measured variables, we can obtain
positive, negative and zero risk differences for a binary
treatment and outcome in the direction of the order, keeping
both the DAG and the observational distribution fixed.
For this purpose we have allowed the mechanisms to ignore
some of their parents and the latent variables to have
sufficiently many states. In order to assign a probability
to each of these possibilities the agent must also specify
a prior over mechanisms.

Our results concern a given choice of potential variables
and a given level of description of the causal system
\citep{rubenstein2017causal,beckers2019abstracting}. For a
single random DAG, agreement of restriction with the directed
part of latent projection for every pair of nested finite
sets is equivalent to almost sure transitive closure
(\cref{prop:induced-poset}). If the agent assigns a distribution
over DAGs separately for each finite set of variables and
requires coherence under latent projection, then with
probability one each vertex has at most one child
(\cref{prop:one-child}). If all these distributions are
obtained by projecting a single exchangeable random DAG
on $\N$, this DAG must be empty almost surely
(\cref{cor:empty}). In \cref{q:characterize} we ask under
what other assumptions on the prior a projected arrow can
disappear when the agent measures an additional variable.

Finally, how could the agent give positive probability to
every finite DAG under restriction and still assign positive
probability, given $C$, to the event that every directed path
from smoking to lung cancer passes through tar deposits?

Let $\Pi$ be an exchangeable prior with full support under
restriction. Let $\Pi_\star$ be the prior of
\cref{ex:unique-mediator}, with $T$ in a class of its own,
$X$ in the first infinite class and $Y$ in the second.
For $0<\varepsilon<1$ put
\[
 \Pi_\varepsilon=(1-\varepsilon)\Pi+\varepsilon\Pi_\star.
\]
Every DAG on a finite set has positive probability under
restriction because of the first component. The second
component assigns probability one to $B\cap C$.
Consequently,
\[
 \Pi_\varepsilon(B)=\varepsilon,\qquad
 \Pi_\varepsilon(B\mid C)=
 \frac{\varepsilon}{(1-\varepsilon)\Pi(C)+\varepsilon}.
\]

In this way the agent can retain full support under
restriction and assign positive probability to $B$, even
after learning that $C$ is the case. In doing so she has
made use of some information about the variables when
specifying her prior. Any mixture of exchangeable priors
over DAGs on $\N$ would still assign probability zero to $B$.

We can therefore ask the agent two questions. What probability
does she assign to the restriction $X\dedge T\dedge Y$ with
no other edge? Given this restriction, what probability does
she assign to the event that every directed path from $X$
to $Y$ passes through $T$? If both probabilities are positive,
an exchangeable prior over DAGs on countably many potential
variables cannot represent her beliefs.

\bibliographystyle{plainnat}
\bibliography{refs}

\appendix
\section{Proofs}\label{app:proofs}

\paragraph{Proof of \cref{lem:order-prior}.}
The labels $U_1,\dots,U_n$ induce a uniformly random ordering $\sigma$ of $[n]$.
Given $\sigma$, every pair is a forward pair in exactly one direction, and each
forward edge is present independently with probability $p$. Hence
$\Prob(\induced{G}{[n]}=g\mid\sigma)=p^{|g|}(1-p)^{\binom{n}{2}-|g|}$ if $\sigma$
is a linear extension of $g$, and $0$ otherwise, and averaging over the $n!$
orderings gives the formula. Under order-MCMC with a uniform prior on orders and
a flat prior on the parent sets compatible with each order, every DAG compatible
with $\sigma$ has probability $2^{-\binom{n}{2}}$ given $\sigma$, which is the
case $p=1/2$. \qed

\paragraph{Proof of \cref{rem:no-constraints}.}
The claim is immediate for $V=\emptyset$. Otherwise, given the
labels of $V$, a vertex $k\in\N\setminus V$ has $U_k<\min_{v\in V}U_v$ and
an edge into every vertex of $V$ with probability $p^{|V|}\min_{v\in V}U_v>0$,
independently across $k$, so such a vertex exists almost surely. Let
$\Lambda\subset\N\setminus V$ be finite and contain it, and let $P^*$ be any
distribution of $X_V$. Let $X_k\sim P^*$ take values in
$\prod_{v\in V}\mathcal{X}_v$, let $X_v$ be the $v$-th coordinate of $X_k$ for $v\in V$, and let every
other variable be constant. This is a causal Bayesian network with graph
$\induced{G}{V\cup\Lambda}$ in which $X_V\sim P^*$. \qed

\paragraph{Proof of \cref{cor:finite-invariance}.}
Write $m=L-r$ and fix two vertices of $V$. All other vertices of $V$ may
be deleted when deciding whether this pair has either edge. A path giving
an edge of the projection cannot use another measured vertex as an
intermediate vertex or as a latent common cause. Measuring $F$ likewise
deletes it for this comparison. For either kind of edge, let $q_k$ be the
probability that the pair lacks that edge with $k$ latent vertices. For
the directed edge we consider the arrow in the direction of the labels.
Deleting vertices can only remove paths, so the probability of losing
this edge is $q_m-q_L$.

Order the two vertices and the $L$ latent ones by their labels.
Let $E_m$ be the event that both measured positions are among the
first $m+2$. Conditional on $E_m$, those positions form a uniform
pair among the first $m+2$, independently of the forward edges.
No later vertex can occur on a directed path ending at either
measured vertex. Hence the conditional probability of lacking the
edge in the full system given $E_m$ is $q_m$. It follows that
\[
 q_L\geq\Prob(E_m)q_m,\qquad
 q_m-q_L\leq\Prob(E_m^c)q_m\leq\frac{2r}{L+2}\,q_m,
\]
since each measured vertex has probability $r/(L+2)$ of being in
the last $r$ positions. By \eqref{eq:finite-integral}, $q_m$ is
at most $(1-p)I_m$ for the arrow and $I_m$ for the bidirected
edge, where $I_m\leq 2/(p^2(m+2))$. Summing over the $\binom n2$
pairs gives the two upper bounds.

For the first lower bound, the probability that no latent vertex precedes
the earlier measured vertex is $2/(k+2)$ with $k$ latent vertices.
Thus with probability $2/(m+2)-2/(L+2)=2d_{L,r}$ there is such a vertex
before measuring $F$ and none afterwards. Choose the earliest one. Its
two edges to the measured pair are both present with probability $p^2$,
independently of the positions. This gives a common cause, and none can
remain after measuring $F$.

For the directed edge, the probability that the two measured vertices are
consecutive in label order is also $2/(k+2)$. Thus with probability
$2d_{L,r}$ some vertex of $F$ lies between them and no remaining latent
vertex does. Choose the first such vertex. It mediates a path of length
two and the direct edge is absent with probability $p^2(1-p)$,
independently of the positions. The path supplies the projected arrow
before $F$ is measured, and no path can supply it afterwards. \qed

\paragraph{A prescribed observational law.}\label{par:prescribed}
Fix the finite measured set $V$ in \cref{cor:commitments} and write
$\mathcal X_V=\prod_{v\in V}\mathcal X_v$ and $D=|\mathcal X_V|$.
On the probability-one event in that corollary, the same finite
$\Lambda_0$ works for \emph{every} strictly positive law $P$ on
$\mathcal X_V$. More precisely, for each finite
$\Lambda_0\subseteq\Lambda\subseteq\N\setminus V$, each $i,j\in V$
with $U_i<U_j$ and each such $P$, there are two networks on
$\induced{G}{V\cup\Lambda}$ with the same state spaces and strictly
positive full joint laws. Both induce $P$ on $X_V$. Writing $X=X_i$
and $Y=X_j$, the first gives $P_Y$ under every $\doop(X=x)$, whereas
the response in the second varies with $x$. We can take the two networks to agree
on every mechanism except that of $Y$. They may depend on the pair
and on $P$.

\begin{proof}
Use the parent $H$ of all measured vertices and the intermediate
vertex $M$ on $X\dedge M\dedge Y$ chosen in \cref{cor:commitments}.
Let $Q$ denote the common measured law of the two networks constructed
there, and $Q_b(x)$ their responses, $b=0,1$. Choose
\[
 0<\alpha<\min_{s\in\mathcal X_V}\frac{P(s)}{Q(s)},\qquad
 R=\frac{P-\alpha Q}{1-\alpha}.
\]
The minimum is positive and at most one. Thus $R$ is a strictly
positive probability law.

We first realize $R$ by noisy readings of a latent vector. For
$0<\varepsilon<1$ let
\[
 K_v(t,s)=(1-\varepsilon)\ind\{t=s\}
             +\frac{\varepsilon}{|\mathcal X_v|},\qquad
 K_\varepsilon=\bigotimes_{v\in V}K_v .
\]
As $\varepsilon\downarrow0$, $K_\varepsilon$ tends to the identity.
For small enough $\varepsilon$, it is invertible and the row vector
$w=RK_\varepsilon^{-1}$ is entrywise positive by continuity at zero.
Since $K_\varepsilon\mathbf1=\mathbf1$, $w\mathbf1=1$. Independent
readings conditional on a vector with law $w$ therefore have joint law
$wK_\varepsilon=R$.

Give $H$ the disjoint union of $\{0,1\}$ and $\mathcal X_V$ as its
state space, ignoring any parents of $H$. The two bit states have mass $\alpha/2$ each, and vector
state $t$ has mass $(1-\alpha)w(t)$. On a bit state, use the original
mechanisms of network $b$ at all measured vertices. On a vector state
$t$, each measured vertex $v$ uses $K_v(t_v,\cdot)$ and ignores all
other inputs. Every measured vertex has $H$ as a parent, so all these
rules are local to the given DAG. The mechanism of $M$ uses only $X$
and stays the same in both branches. All remaining latent vertices
may be independent fair bits, and all unused inputs are ignored.
Every local probability is positive. The measured law in either
network is $\alpha Q+(1-\alpha)R=P$.

Intervening on $X$ leaves the law of $H$ unchanged. In the vector
branch $Y$ reads only $H$, so in network $b$ the response is
\[
 F_b(x)=\alpha Q_b(x)+(1-\alpha)R_Y.
\]
Since $Q_0(x)=Q_Y$, $F_0(x)=P_Y$. For any two values $x,x'$,
$F_1(x)-F_1(x')=\alpha[Q_1(x)-Q_1(x')]$, which is nonzero for
some pair by \cref{cor:commitments}.
\end{proof}

\paragraph{The sign of a binary effect.}
For binary $X,Y$, use the channels of \cref{sec:binary} in the bit branch.
Let $L_0,L_1$ be the two conditional probability tables of $Y$ just
constructed. Replacing $L_0$ by $L_\tau=L_0+\tau(L_1-L_0)$ gives a
valid strictly positive table for all $\tau$ in a neighbourhood of
zero, including negative $\tau$, since the tables are finite, their
rows sum to one and $L_0$ is strictly positive. Only one factor of
the joint law varies. Both the measured law and the law under
$\doop(X=x)$ are therefore affine in $\tau$. The former remains $P$,
whereas the difference in probabilities of $Y=1$ under
$\doop(X=1)$ and $\doop(X=0)$ is $0.4\alpha\tau$. Thus for each
positive $P$ the possible risk differences include an open interval
about zero. Its width may depend on $P$.

\paragraph{If all latent variables are binary.}
The proof above uses $D+2$ states for $H$, independently of $P$.
Under $\Wp$ one can instead choose a possibly larger finite witness
set and use only binary latent variables. Put
$k=\lceil\log_2(D+2)\rceil$ and $u=\min_{v\in V} U_v$. Conditional
on the measured labels, a block of $k$ latent vertices precedes all
of $V$, has all forward edges within the block and has every edge
from the block into $V$ with probability
\[
 u^k p^{\binom{k}{2}+k|V|}>0.
\]
Disjoint candidate blocks give independent trials. Almost surely a
suitable block exists. Its vertices precede the measured endpoints
and hence are distinct from the intermediate vertices. Include the
block and the intermediate vertices among the witnesses.

Map the $2^k$ bit strings onto the $D+2$ states of $H$ and divide each
state's mass equally among its preimages. This gives a strictly
positive law on the bits. By the chain rule the complete ordered
block realizes it using strictly positive binary mechanisms. Each
measured vertex sees all the bits and can apply the same map in its
own mechanism. The decoded value has the required law both before
and after intervening on $X$. This uses only the vertices of the
chosen finite DAG. It need not work on a prescribed small DAG with
a single binary common parent. Neither construction assigns prior
probabilities to the mechanisms.

\paragraph{Proof of \cref{prop:induced-poset}.}
If $G$ is transitively closed, every directed path from $i$ to $j$ in
$\induced{G}{\bar V}$ comes with the edge $i\dedge j$, so that
$\projdir{V}(\induced{G}{\bar V})=\induced{G}{V}$. Conversely, take $V=\{i,j\}$
and $\bar V=\{i,j,k\}$. The projection contains $i\dedge j$ whenever
$i\dedge k\dedge j$ in $G$, so coherence forces $i\dedge j\in G$. Applying this to
the countably many triples shows that, almost surely, $i\dedge k\dedge j$ implies
$i\dedge j$, so that the edge relation is transitive. In the exchangeable case it
is then an exchangeable random strict partial order, and, by
the correspondence between exchangeable random posets and random
poset limits in \citet{janson2011poset} together with the ordered
kernel representation of \citet[Thm.~1.7]{hladky2015poset}, its law is a
mixture of laws of $G_W$ over order-compatible kernels $W$, and the mixture is
almost surely transitively closed if and only if almost every component is. As
shown above, $G_W$ is almost surely transitively closed if and only if, for
every triple of distinct vertices $i,k,j$, the event that $i\dedge k\dedge j$
without $i\dedge j$ has probability zero. By exchangeability, this probability
is the same for all triples. Given labels $x,y,z$ for $i,k,j$, the event has
probability $W(x,y)W(y,z)(1-W(x,z))$, and integrating over $y$ gives
$W^{(2)}(x,z)(1-W(x,z))$. This quantity is nonnegative, so its integral over
all labels vanishes precisely when $W(x,z)=1$ for almost every $(x,z)$ with
$W^{(2)}(x,z)>0$. \qed

\paragraph{Proof of \cref{prop:one-child}.}
The first part is proved in the text. Conversely, let every vertex of $g$ have
at most one child. Any two directed paths starting
at the same vertex must agree up to the end of the shorter one.
If $\proj{V}(g)$ contained $i\bedge j$, some $k\notin V$ would
have latent paths to both $i$ and $j$. The longer path would pass
through the measured endpoint of the shorter one, a contradiction.
In the same way, if $i\dedge j$ and
$i\dedge j'$ were in $\proj{V}(g)$ with $j\neq j'$, the path from $i$ to one of
them would pass through the other. \qed

\paragraph{Proof of the claims in \cref{ex:path}.}
\emph{Coherence.} Let $V\subset V'$ and $G'\sim\Pi_{V'}$. By
\cref{prop:one-child}, $\proj{V}(G')$ is a DAG. It contains $v\dedge w$ if and
only if $v$ precedes $w$ in the order of $V'$ and no element of $V$ lies between
them, that is, if $v$ and $w$ are consecutive in the order induced on $V$, which
is uniform. Hence $\proj{V}(G')\sim\Pi_V$.

\emph{No random DAG on $\N$.} Suppose that $G$ realizes the prescribed
projection laws. Fix distinct $i,j$. An original arrow survives in every
projection that contains its endpoints, so for $n\ge\max\{i,j\}$,
\[
   \Prob(i\dedge j\in G)
   \le \Prob\bigl(i\dedge j\in\proj{[n]}(G)\bigr)
   =\frac{(n-1)!}{n!}=\frac1n.
\]
Indeed, $j$ must immediately follow $i$ in the uniform order, and the
ordered pair can be counted as one block. Letting $n$ tend to infinity
shows that each original arrow has probability zero. There are countably
many possible arrows, so $G$ is empty almost surely. Yet its projection
onto $\{i,j\}$ is required to contain an arrow almost surely. \qed

\section{Computations}\label{app:computations}

The accompanying programs are iavailable as ancillary files on the arXiv page of this article. We used Python 3.9.6 and NumPy 2.0.2 for the
computations reported here. The simulation programs specify the seeds.

\paragraph{Exact enumeration.}
Using \texttt{enumeration.py}, for $n=3,4,5$ we enumerate the $3^{\binom{n}{2}}$ patterns of adjacencies, keep
the acyclic ones, weight each DAG by $1$ under $\PU_n$ and by $\lin(g)$ under
$\PO_n$, computing $\lin(g)$ by dynamic programming over subsets, and group DAGs
into Markov equivalence classes by skeleton and v-structures
\citep{verma1990equivalence}. There are $11$, $185$ and $8{,}782$ classes for
$n=3,4,5$. For each class of positive probability we compare the
conditional probabilities of $i\anc{G}j$ under the two priors.
Maximizing the absolute difference over the classes and ordered
pairs gives $1/12$, $1/8$ and $1/5$, respectively. The unconditional
probabilities are given in \cref{tab:ancestry}.
For larger $n$, posterior probabilities of ancestral claims under the uniform prior can be computed exactly by dynamic programming \citep{chen2015exact}.

\begin{table}[H]
\centering
\caption{Number of labeled DAGs on $[n]$, prior probabilities of two graphical
claims about fixed vertices $i\neq j$, and expected number of edges under
$\PU_n$ and $\PO_n$, by exact enumeration (\cref{app:computations}).}
\label{tab:ancestry}
\begin{tabular}{@{}r r ccc ccc@{}}
\toprule
 & & \multicolumn{3}{c}{$\PU_n$} & \multicolumn{3}{c}{$\PO_n$} \\
\cmidrule(lr){3-5}\cmidrule(lr){6-8}
$n$ & $|\DAGs{[n]}|$ & $\Prob(i\dedge j)$ & $\Prob(\text{comparable})$ & $\mathbb{E}|G|$
    & $\Prob(i\dedge j)$ & $\Prob(\text{comparable})$ & $\mathbb{E}|G|$ \\
\midrule
3 & 25       & 0.320 & 0.720 & 1.92 & 0.250 & 0.542 & 1.50 \\
4 & 543      & 0.309 & 0.762 & 3.71 & 0.250 & 0.581 & 3.00 \\
5 & 29{,}281 & 0.301 & 0.796 & 6.02 & 0.250 & 0.617 & 5.00 \\
\bottomrule
\end{tabular}
\end{table}

\paragraph{Comparability under $\Wp$.}
Two vertices with labels $u<v$ can be joined only through vertices with labels
in $(u,v)$. If $m$ such vertices are processed in increasing order of their
labels, the number $R$ of them reachable from the lower vertex, counting the
lower vertex itself, is a Markov chain in which the next vertex becomes reachable
with probability $1-(1-p)^R$, and the upper vertex is reachable with probability
$1-(1-p)^R$ at the end. The exact distribution of a closely related quantity,
the number of vertices reachable from a source in a random acyclic digraph, was
obtained by \citet{simon1993distribution}. In $[n]$ the number of vertices between two fixed ones is
$m$ with probability $2(n-1-m)/(n(n-1))$. This gives the exact values of
\cref{tab:comparability}. For $p=1/2$ and $n=5$ we recover the value $0.617$ of
\cref{tab:ancestry}.

\begin{table}[H]
\centering
\caption{Exact probability that two fixed vertices are comparable in
$\induced{G}{[n]}$, for $G$ generated by $\Wp$.}
\label{tab:comparability}
\begin{tabular}{@{}l ccccc@{}}
\toprule
 & \multicolumn{5}{c}{$n$} \\
\cmidrule(l){2-6}
 & 5 & 10 & 20 & 50 & 100 \\
\midrule
$p=1/2$ & 0.617 & 0.745 & 0.855 & 0.938 & 0.968 \\
$p=0.1$ & 0.109 & 0.127 & 0.171 & 0.342 & 0.568 \\
\bottomrule
\end{tabular}
\end{table}

\paragraph{A prespecified mediator.}
Let $C_N$ denote the probability of comparability in a system of
size $N$. The initial arrow is present with probability
$\Prob(E_{\rm arr})=C_{L+2}$. Deleting $t$ gives $\Prob(D_t)=C_{L+2}-C_{L+1}$. The
recursion above also gives $h_m=\mathbb{E}[(1-p)^{R}]$ after $m$
intermediate vertices, as used in \eqref{eq:known-mediator}. To compute
$\Prob(M_t)$, condition on $t$ lying between $i$ and $j$. If the
two successive gaps contain $a$ and $b$ vertices, the paths on the
two intervals use disjoint sets of edges. There are $L-a-b$ placements
of the triple with these gaps. Hence
\[
 \Prob(M_t)=\frac{1}{3\binom{L+2}{3}}
 \sum_{\substack{a,b\geq0\\a+b\leq L-1}}(L-a-b)(1-h_a)(1-h_b).
\]

\paragraph{Latent projection.}
For $|V|=3$ observed vertices and $L$ latent ones, we draw $\induced{G}{V\cup\Lambda}$
under $\Wp$ and compute its latent projection onto $V$. For $p=0.1$ and
$L=10$, saturation is rare. In $10^6$ replicates, $38$ projections were
saturated (\texttt{sat\_check.py}). For each of the other entries
we use $2{,}000$ replicates (\texttt{projection\_check.py}).
We checked both projection algorithms against a direct implementation
of \cref{def:projection} on $1{,}200$ random instances.

\begin{table}[H]
\centering
\caption{Monte Carlo estimates of the probability that
$\proj{V}(\induced{G}{V\cup\Lambda})$ is saturated, with one standard error
in parentheses or after $\pm$, for
$|V|=3$ and $|\Lambda|=L$. The estimate for $p=0.1$ and $L=10$ uses
$10^6$ replicates, and the others use $2{,}000$. The last row gives the lower bound
$1-36/(L+2)$ of \cref{cor:finite-latent} for $p=1/2$. For comparison, the
probability that $\induced{G}{V}$ is complete is $1/8$ for $p=1/2$.}
\label{tab:projection-sim}
\begin{tabular}{@{}l cccc@{}}
\toprule
 & \multicolumn{4}{c}{$L$} \\
\cmidrule(l){2-5}
 & 10 & 50 & 200 & 1000 \\
\midrule
$p=1/2$ & 0.238 (0.010) & 0.734 (0.010) & 0.926 (0.006) & 0.983 (0.003) \\
$p=0.1$ & $(3.8\pm0.6)\times10^{-5}$ & 0.018 (0.003) & 0.356 (0.011) & 0.821 (0.009) \\
Bound, $p=1/2$ & -- & 0.308 & 0.822 & 0.964 \\
\bottomrule
\end{tabular}
\end{table}

\paragraph{Measuring one more variable.}
For $|V|=2$ observed vertices, $L$ latent ones and $p=1/2$, we draw
$\induced{G}{V\cup\Lambda}$ under $\Wp$, choose one latent vertex at random,
and compare $\proj{V}(\induced{G}{V\cup\Lambda})$ with the graph over $V$
obtained when that vertex is measured. We use \texttt{sim\_invariance.py} with
$200{,}000$ replicates for $L=10,20$, $400{,}000$ for $L=40,80$ and
$300{,}000$ for $L=160$.

\begin{table}[H]
\centering
\small
\caption{Probability that measuring one more latent vertex removes an
edge between two measured vertices under $W_{1/2}$, for $L$ latent
vertices. Monte Carlo estimates, standard errors (in parentheses) and
bounds from \cref{cor:finite-invariance} are all multiplied by $1000$.
For comparison we also give $1000(C_{L+2}-C_{L+1})$ for arrow loss,
using the recursion above.}
\label{tab:invariance-sim}
\begin{tabular}{@{}l ccccc@{}}
\toprule
 & \multicolumn{5}{c}{$L$} \\
\cmidrule(l){2-6}
 & 10 & 20 & 40 & 80 & 160 \\
\midrule
Arrow removed & 14.88 (0.27) & 5.62 (0.17) & 1.605 (0.063) & 0.485 (0.035) & 0.117 (0.020) \\
\quad recursion & 15.384 & 5.658 & 1.692 & 0.461 & 0.120 \\
\quad lower bound & 1.89 & 0.541 & 0.145 & 0.0376 & 0.00959 \\
\quad upper bound & 60.6 & 17.3 & 4.65 & 1.20 & 0.307 \\
Some edge removed & 44.87 (0.46) & 14.62 (0.27) & 3.988 (0.100) & 1.098 (0.052) & 0.307 (0.032) \\
\quad lower bound & 3.79 & 1.08 & 0.290 & 0.0753 & 0.0192 \\
\quad upper bound & 182 & 51.9 & 13.9 & 3.61 & 0.920 \\
\bottomrule
\end{tabular}
\end{table}

\end{document}